\documentclass[english,12pt,oneside]{article}

\usepackage[margin=1in]{geometry}
\usepackage[T1]{fontenc}
\usepackage[bottom,flushmargin]{footmisc}

\usepackage{mymacros-paper}

\newcommand{\numhighlight}[1]{#1}
\usepackage{placeins}
\graphicspath{{Figs/}}

\numberwithin{equation}{section}

\usepackage[toc,page]{appendix}
\usepackage[authoryear]{natbib}

\usepackage{lmodern}
\usepackage{hyperref}
\hypersetup{hidelinks}

\title{Ambiguity operator under sublinear expectations}

\author{Yifan Li\thanks{Corresponding author:
\href{mailto:yifan.li@uwo.ca}{yifan.li@uwo.ca}.}}
\author{Hao Yu}
\author{Reg Kulperger}
\affil{Department of Statistical and Actuarial Sciences\\
University of Western Ontario, London, Ontario, Canada}
\date{}

\begin{document}

\maketitle

\begin{abstract}
We introduce and study the \emph{ambiguity operator} under
sublinear expectations, defined as the difference between
upper and lower expectations.
While these expectations describe extreme expected values
under model uncertainty, their difference makes certain
departures from linearity explicit, particularly under
algebraic operations, and reveals the effects of different
notions of independence.
For transformed random variables, we interpret ambiguity
as the \emph{directional width} of a distributional
uncertainty set.
This viewpoint yields connections with probability metrics
and allows uncertainty magnitudes to be examined and
compared through test functions.
Some transformations have zero ambiguity even when the
underlying distribution is uncertain.
Motivated by this phenomenon, we introduce the
\emph{ambiguity null space} and show that it is a linear
subspace on which the sublinear distribution functional
becomes linear; we also establish its stability under limits.
The directional viewpoint further motivates the study
of ambiguity across structured families of test functions.
In particular, we introduce the \emph{ambiguity spectrum}
based on Fourier test functions, providing a
frequency-indexed view of distributional uncertainty.
We study the spectra of classical normal, $\M$-normal,
and $G$-normal distributions and illustrate the approach
using filtered S\&P 500 log returns.
These examples illustrate how the ambiguity spectrum
can reveal differences in uncertainty structures
and provide guidance for investigating features of
the underlying uncertainty set.
Overall, the ambiguity operator provides a systematic
perspective on sublinear expectations, by making
departures from linearity explicit and revealing
directional features of distributional uncertainty.
\end{abstract}



\tableofcontents

\section{Introduction}
\label{sec:introduction}

In classical probability, uncertainty is typically described through
a single probability measure. When the underlying probability model
is not uniquely determined, however, it is natural to consider a
family of plausible probability measures
\begin{equation*}
    \myset{P}
    =
    \{\lprob_{\theta}:\theta\in\Theta\}.
\end{equation*}
Given a random variable $X$ of interest, how can we quantify
the variation in its expectations across the models in $\myset{P}$,
and what can this variation tell us about the underlying uncertainty?
Such questions arise naturally in the study of model uncertainty
and ambiguity
\citep{knight1921risk,ellsberg1961risk,gilboa1989maxmin},
as well as distributionally robust optimization
\citep{kuhn2025distributionally}.
In this paper, we investigate these questions through a simple
width operator and study the mathematical structures revealed
by this viewpoint.

A natural starting point is the range of possible expectations of $X$
under $\myset{P}$, whose extreme values determine the interval
\begin{equation}
    \left[
        \inf_{\theta\in\Theta}\lexpt_{\theta}[X],
        \sup_{\theta\in\Theta}\lexpt_{\theta}[X]
    \right].
    \label{eq:expt-intvl}
\end{equation}
In particular, the upper endpoint gives the functional
(or the upper expectation)
\begin{equation}
    \expt[X]
    =
    \sup_{\theta\in\Theta}\lexpt_{\theta}[X].
    \label{eq:sublinear-functional}
\end{equation}
Functionals of this form arise in several frameworks for uncertainty,
including upper expectations in robust statistics
\citep{huber1981robust}, upper previsions in imprecise probability
\citep{walley1991statistical}, and coherent risk measures
\citep{artzner1999coherent}.
Related representations of risk measures under model uncertainty are studied by \citet{bion2012risk}.
Starting from such a functional $\expt$, we can study its properties and related mathematical structures directly. In particular, \ref{eq:sublinear-functional} defines a sublinear expectation, connecting naturally to the framework of sublinear expectations and the theory of $G$-expectation introduced by \citet{peng2007G,peng2008multi}; see also \citet{peng2019nonlinear} for a comprehensive treatment.

A simple way to quantify the model uncertainty or ambiguity in the expectation of
$X$ under $\myset{P}$ is through the width of the interval \ref{eq:expt-intvl},
namely
\[
    \sup_{\theta\in\Theta}\lexpt_{\theta}[X]-
    \inf_{\theta\in\Theta}\lexpt_{\theta}[X].
\]
Since the lower expectation is
$
    -\expt[-X]
    =
    \inf_{\theta\in\Theta}\lexpt_{\theta}[X]
$,
this width can be written as
\[
    \expt[X]+\expt[-X].
\]
We call the quantity above the \emph{ambiguity width} of $X$ (or ambiguity of $X$ in short) and denote it by $\amb[X]$, where $\amb$ is the \emph{ambiguity operator}.

The ambiguity operator is elementary in its underlying idea: it
measures the width of an interval and, more generally, is closely
related to support functions and widths of convex sets \citep{schneider1993convex}.
In the context of imprecise probability,
the difference between upper and lower previsions has been referred to
as the degree of imprecision; see Section~5.1 of
\cite{walley1991statistical}.
\cite{chambers2007degree}
further study the degree of imprecision and its convex-geometric representation in a finite-state setting. %

Our purpose is to introduce this basic idea systematically as an operator
under sublinear expectations and to investigate the structures that arise
from this viewpoint (see Chapter~5 of \citet{li2022statistical} for a
preliminary exploration motivated by testing for distributional uncertainty).
While the upper and lower expectations characterize
the extreme expected values under model uncertainty,
the ambiguity operator focuses on the magnitude
of their difference.
In particular, this perspective makes certain
departures of a sublinear expectation from
linearity \emph{explicit} and, when applied to
transformations of random variables, provides
a \emph{directional view} of distributional
uncertainty.

We first study the behavior of the ambiguity
operator under common algebraic operations,
including scaling, addition, and products.
These properties make certain departures from
classical linearity explicit and identify
conditions under which familiar linear
expectation identities are recovered.
For example, while a sublinear expectation is
generally subadditive rather than additive,
the ambiguity operator provides a sharp bound
on the additivity gap:
\[
0\leq
\expt[X]+\expt[Y]-\expt[X+Y]
\leq \min\{\amb[X],\amb[Y]\}.
\]
In particular, additivity is recovered if either
$X$ or $Y$ has zero ambiguity.
The results for products further reveal the role
of independence, including the distinction between
the asymmetric $G$-independence and the symmetric
$\M$-independence introduced by \cite{li2026mstructure}.

We next consider the ambiguity of transformations
$\varphi(X)$ of a random variable $X$.
The distribution of a random variable can be
characterized through its expectations under a
suitable class of test functions, both in
classical probability and under sublinear
expectations (see \ref{defn:G-distn}).
Under distributional uncertainty, different
test functions may reveal different aspects
of the uncertainty across possible distributions.
This motivates studying $\amb[\varphi(X)]$,
where $\varphi$ may represent, for example,
a loss or utility function. Under the representation
\ref{eq:sublinear-functional} of sublinear
expectations, the distributional uncertainty
associated with $X$ is described by the family
\begin{equation}
    \myset{P}_{X}
    \coloneqq
    \{
        \lprob_{\theta}\circ X^{-1}
        :
        \lprob_{\theta}\in\myset{P}
    \},
    \label{eq:set-P-X}
\end{equation}
where $\lprob_{\theta}\circ X^{-1}$ denotes
the law of $X$ under $\lprob_{\theta}$.
Understanding the structure of a distributional
uncertainty set $\myset{P}_X$, also known as an
ambiguity set, is important in robust prediction
and decision-making, where its specification
can affect the resulting outcomes.

\begin{figure}[tbp]
    \centering
    \includegraphics[width=0.8\textwidth]
    {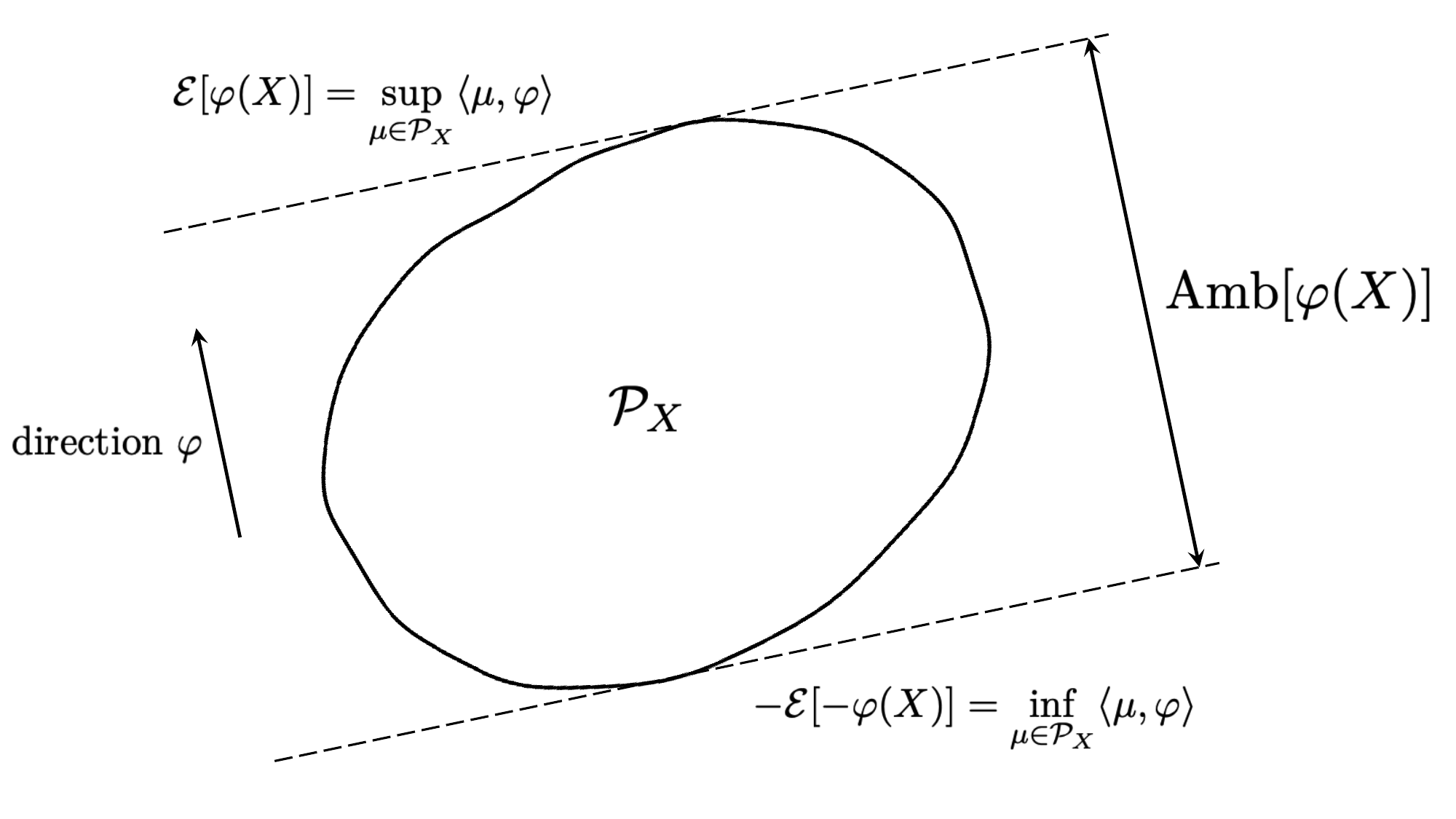}
    \caption{
        Schematic illustration
        of $\amb[\varphi(X)]$ as the
        directional width
        of the distributional uncertainty set
        $\myset{P}_{X}$.
        Under the pairing
        $\langle\mu,\varphi\rangle
        \coloneqq\int\varphi\diff\mu$,
        the width is the difference between the corresponding
        upper and lower expectation levels in the direction
        specified by $\varphi$. For a scale-normalized interpretation, one may
    restrict to $\varphi$ with Lipschitz constant one.
    }
    \label{fig:ambiguity-directional-width}
\end{figure}

The ambiguity operator provides a directional
view of the distributional uncertainty set
$\myset{P}_X$.
For each test function $\varphi$, the quantity
$\amb[\varphi(X)]$ measures the variation
in its expected value across the
representing probability measures.
Indeed, writing
$\mu(\varphi)\coloneqq\int\varphi\diff\mu$,
we have
\[
    \amb[\varphi(X)]
    =
    \sup_{\mu,\nu\in\myset{P}_{X}}
    \abs{\mu(\varphi)-\nu(\varphi)}.
\]
Thus, $\amb[\varphi(X)]$ represents the
\emph{directional width} of $\myset{P}_X$
in the direction specified by $\varphi$,
as illustrated in
\ref{fig:ambiguity-directional-width}.
This viewpoint also connects naturally
with probability metrics defined through
classes of test functions
\citep{muller1997integral}.
In particular, the supremum of
$\amb[\varphi(X)]$ over all $1$-Lipschitz
test functions equals the diameter of
$\myset{P}_X$ under the Wasserstein
$1$-distance (\ref{prop:amb-W1}).

The directional viewpoint leads to an important
observation: even when $\myset{P}_X$ is not a
singleton, it may have zero width along certain
test-function directions.
In other words, some transformations
$\varphi(X)$ may have the same expectation
under all representing probability measures.
This motivates the \emph{ambiguity null space}, consisting of
test functions $\varphi$ for which $\amb[\varphi(X)]=0$.
Since $\ambfn_X[\varphi]:=\amb[\varphi(X)]$ defines a seminorm,
its kernel forms a \emph{linear} subspace.
More importantly, the sublinear distribution functional becomes
linear when restricted to this space, allowing us to leverage
linear-space methods
in studying distributional uncertainty.
We further establish stability of the null space under suitable
limits, including monotone and dominated convergence
(\ref{prop:amb-null-dominated}).
Together, these properties provide a useful framework for further analysis, particularly for investigating the formulation of test functions and the aspects of distributional uncertainty they reveal.

As an example of a structured family of test functions,
we consider a Fourier class, leading to the
\emph{ambiguity spectrum} of $X$.
Although Fourier test functions are widely used to characterize
distributions in classical probability and statistics,
the corresponding arguments do not carry over directly
to sublinear expectations due to the loss of linearity.
Nevertheless, the linearity and stability of the ambiguity null space
suggest that suitable families of test functions can be used
to characterize distributional uncertainty.
Indeed, a random variable has distributional uncertainty
if and only if its ambiguity spectrum is nonzero at some frequency.
The spectrum provides a frequency-indexed view of
distributional uncertainty, allowing us to visualize
and compare the ambiguity revealed by different test functions.

For illustration, we first examine the ambiguity spectra
of classical normal, $\M$-normal, and $G$-normal
distributions, the latter two representing important
forms of distributional uncertainty with variance uncertainty.
We then apply the approach to AR(1)-filtered S\&P 500 log returns,
motivated by the possibility of distributional shifts over time.
In the empirical comparison, the cosine ambiguity spectrum exhibits a gradual decay after its initial peak, similar to but slower than that of the $\M$-normal benchmark, while the $G$-normal cosine spectrum remains approximately constant over the displayed higher-frequency range.
The sine ambiguity is largely consistent with the sampling
variability observed in the simulations.
These examples illustrate how different uncertainty structures
can produce distinct spectral patterns, providing guidance
for investigating and specifying the underlying uncertainty set.

The remainder of the paper is organized as follows.
After introducing the sublinear expectation framework and
the $\M$-structure in \ref{sec:pre},
we develop the basic properties and representations of
the ambiguity operator in \ref{sec:amb},
including its connections with probability metrics.
We then turn to ambiguity under test functions in
\ref{sec:amb-test}, with particular attention to
distributional certainty and the structure and stability
of the ambiguity null space and level sets.
\ref{sec:amb-spectrum} introduces the ambiguity spectrum, with illustrations
for normal distributions and filtered S\&P 500 log returns.
\ref{sec:conclusion-discussions} concludes the paper
and discusses future directions. \ref{sec:pf} provides selected proofs;
\ref{sec:ap-amb-spec} gives additional empirical comparisons.
The implementation code for the numerical and empirical illustrations
is available at \url{https://github.com/YifanMath/ambiguity-spectrum}.

\section{Preliminaries}
\label{sec:pre}

\subsection{Sublinear expectation space}
\label{subsec:expt-space}

We begin with a family of probability measures and use it to construct a sublinear expectation space.
Consider a family
$
\myset{P}\coloneqq\{\lprob_{\theta}:\theta\in\Theta\}
$
of probability measures on a measurable space
$(\Omega,\sigmafield{F})$.
For each $\theta\in\Theta$, $\lexpt_{\theta}$ denotes the linear expectation under $\lprob_{\theta}$.
We write $\lexpt$ when the underlying probability measure is clear from the context.
The space of all real-valued random variables on $(\Omega,\sigmafield{F})$ is denoted by $L_0(\Omega)$.
Define
\begin{equation}
    \myset{H}
    \coloneqq
    \Bigl\{
    X\in L_0(\Omega):
    \sup_{\theta\in\Theta}
    \lexpt_{\theta}[\abs{X}]<\infty
    \Bigr\}.
    \label{eq:H-L1}
\end{equation}

Then $\myset{H}$ is a linear space of random variables. In particular, it satisfies: %
\begin{enumerate}
\item[(a)] $c\in\myset{H}$ for every constant $c\in\numset{R}$;
\item[(b)] if $X\in\myset{H}$, then $\abs{X}\in\myset{H}$.
\end{enumerate}

The family $\myset{P}$ induces a functional $\expt:\myset{H}\to\numset{R}$ defined by
\begin{equation}
\expt[X]
\coloneqq
\sup_{\theta\in\Theta}\lexpt_{\theta}[X].
\label{eq:expt-represent}
\end{equation}
The functional $\expt$ becomes a sublinear expectation:
for any $X,Y\in\myset{H}$, %
\begin{enumerate}
\item (Monotonicity) For any $X\geq Y$, $\expt[X]\geq\expt[Y]$.
\item (Constant preserving) For any $c\in\numset{R}$, $\expt[c]=c$.
\item (Subadditivity) $\expt[X+Y]\leq\expt[X]+\expt[Y]$.
\item (Positive homogeneity) For any $\lambda\geq0$, $\expt[\lambda X]=\lambda\expt[X]$.
\end{enumerate}
Moreover, the triplet $(\Omega,\myset{H},\expt)$ forms a sublinear expectation space.

\begin{rem}[A setup from a sublinear functional]
\label{rem:setup-functional}
We can also start from a given set $\Omega$ and a linear
space
of real-valued
functions that satisfies
the properties (a) and (b) listed above. %
Then define a sublinear expectation as a functional $\expt:\myset{H}\to\R$
that satisfies the four properties.
The sublinear expectation $\expt$ can be represented
as the supremum of a family
$\{\lexpt_{\theta}:\theta\in\Theta\}$
of linear functionals, as in \ref{eq:expt-represent}.
More details can be found in \cite{peng2019nonlinear} (Sections~1.1 and 1.2).
\end{rem}

Let $X=(X_1,\dotsc,X_d)$ denote a random vector,
i.e. a measurable mapping from $\Omega$ to $\R^d$.
We denote by $\myset{H}^d$ the space of random vectors
with $X_i\in\myset{H}$ for $i=1,\dotsc,d$.
Unless otherwise specified, random variables and
random vectors are not assumed to belong to
$\myset{H}$ or $\myset{H}^d$, respectively.
Whenever $\expt$ is applied, its argument is
assumed to belong to its domain $\myset{H}$.

Throughout the paper, we frequently consider transformations
$\varphi(X)$ of a random vector $X$ by test functions
$\varphi:\R^d\to\R$ from a function class $\fspgen(\R^d)$.
The following classes of test functions will be used:
\begin{itemize}
	\item $\fspacedef(\R^d)$: the linear space of all
	bounded and Lipschitz functions.

	\item $\fspCb(\R^d)$: the space of all bounded
	continuous functions.

	\item $\fsplip(\R^d)$: the space of all Lipschitz
	functions.

	\item $\fspace(\R^d)$: the linear space of functions
	satisfying the following locally Lipschitz property
	\[
	\abs{\varphi(x)-\varphi(y)}
	\leq C_\varphi (1+\abs{x}^k+\abs{y}^k)\abs{x-y},
	\]
	for $x,y\in\R^d$, some non-negative integer $k$,
	and $C_\varphi>0$ depending on $\varphi$.
\end{itemize}
We may simply write $\varphi\in\fspgen$ as a shorthand
for $\varphi\in\fspgen(\R^d)$ if the domain of $\varphi$
is clear from the context.

We say that $\myset{H}$ is \emph{closed} under the
test function class $\fspgen$ if, for every $d\geq 1$,
\[
X\in\myset{H}^d
\implies \varphi(X)\in\myset{H}
\text{ for any }\varphi\in\fspgen(\R^d).
\]

Under our construction \ref{eq:H-L1} of $\myset{H}$,
for any random vector $X$ and any bounded Borel
measurable function $\varphi$, we have
$\varphi(X)\in\myset{H}$.
In particular, $\myset{H}$ is closed under
$\fspCb$ and $\fspacedef$.

Moreover, for any $\varphi\in\fsplip$ with Lipschitz
constant $L$,
\[
\abs{\varphi(X)}
\leq \abs{\varphi(0)}+L\abs{X}.
\]
Thus, $\varphi(X)\in\myset{H}$ whenever
$X\in\myset{H}^d$, and $\myset{H}$ is also closed
under $\fsplip$.

In general, $\myset{H}$ need not be closed under
$\fspace$ without additional moment conditions.
We adopt $\fspacedef$ as the test function class
for defining distributions and independence,
so that these notions can be defined for random
vectors without imposing moment conditions.
Extensions to broader classes of test functions
under suitable integrability conditions are discussed
in \ref{subsec:test-fn-space}.

We next review the basic notions under sublinear expectations. Further details can be found in \cite[Chapters 1 and 2]{peng2019nonlinear}.

\begin{defn}[Distributions]
\label{defn:G-distn}
Under a sublinear expectation $\expt$, we define
the following notions for $\R^d$-valued random vectors.
\begin{enumerate}
    \item Random vectors $X$ and $Y$ are
    \emph{identically distributed}, denoted by
    $X\eqdistn Y$, if
    \[
    \expt[\varphi(X)]=\expt[\varphi(Y)],
    \qquad \text{for any }\varphi\in\fspacedef.
    \]

    \item The distribution of $X$ is
    \emph{no stronger than} that of $Y$,
    denoted by $X\ledist Y$, if
    \[
    \expt[\varphi(X)]\leq\expt[\varphi(Y)],
    \qquad \text{for any }\varphi\in\fspacedef.
    \]

    \item A sequence $\{X_n\}_{n=1}^\infty$
    \emph{converges in distribution} to $X$,
    denoted by $X_n\convergeto{\dist}X$, if
    \[
    \lim_{n\to\infty}\expt[\varphi(X_n)]
    =\expt[\varphi(X)],
    \qquad \text{for any }\varphi\in\fspacedef.
    \]
\end{enumerate}
\end{defn}

\begin{rem}
\label{rem:distn-diff-expt}
The notions in \ref{defn:G-distn} also apply to
random vectors defined on different underlying
spaces with their respective sublinear expectations.
For instance, if $X$ and $Y$ are defined on
$\Omega_1$ and $\Omega_2$ with sublinear expectations
$\expt_1$ and $\expt_2$, respectively, then
$X\eqdistn Y$ means
$\expt_1[\varphi(X)]=\expt_2[\varphi(Y)]$
for all $\varphi\in\fspacedef$.
The other notions are extended analogously.
\end{rem}

We next introduce independence under sublinear
expectations, referred to here as
$G$-independence to distinguish it from
$\M$-independence introduced later in
\ref{defn:M-indep}.
The prefix $G$- follows the convention of
referring to the sublinear expectation framework
as the $G$-expectation framework. More precisely, $G$-expectation refers
to the sublinear expectation associated with $G$-Brownian motion, where
$G$ is the generator of the corresponding nonlinear partial differential
equation (PDE); see \cite[Section 3.1]{peng2019nonlinear}.

\begin{defn}[$G$-independence]
\label{defn:G-indep}
	A random vector $Y$ is $G$-independent from $X$, denoted by $X\seqind Y$, if for any $\varphi\in \fspacedef$,
	\begin{equation*}
		\expt[\varphi(X,Y)]=\expt[\expt[\varphi(x,Y)]_{x=X}].
	\end{equation*}
\end{defn}

\begin{rem}%
\label{rem:G-indep-asymmetry}
An important feature of $G$-independence is its
\emph{asymmetry}: $X\seqind Y$ ($Y$ is independent
of $X$) does not, in general, imply $Y\seqind X$
($X$ is independent of $Y$).
This asymmetry is illustrated in
\cite[Example 1.3.15]{peng2019nonlinear}.
We therefore use the notation $\seqind$ to
emphasize the direction of independence.
\end{rem}

Due to its asymmetry, $G$-independence is often
referred to as \emph{sequential independence}
in the context of sequences.
A sequence $\{X_i\}_{i=1}^n$ is said to be
sequentially independent if
$(X_1,\ldots,X_i)\seqind X_{i+1}$
for $i=1,\ldots,n-1$.
We denote this relation by
\begin{equation*}
X_1\seqind X_2\seqind\cdots\seqind X_n.
\end{equation*}

When both $X$ and $Y$ exhibit distributional
uncertainty, the direction of $G$-independence
can affect their joint distribution.
In \ref{subsec:Product}, we illustrate this
effect through the ambiguity of their product.

We next introduce two fundamental forms of
distributional uncertainty in this framework.
The maximal distribution arises as the limiting
distribution in the law of large numbers under
sublinear expectations, while the $G$-normal
distribution arises in the central limit theorem
under $G$-independence; see
\cite[Section 2.4]{peng2019nonlinear}.

\begin{defn}[Maximal distribution]
\label{defn:maximal}
A random vector $V$ follows the \emph{maximal
distribution} $\Maximal(\Gamma)$ if there exists a
nonempty, bounded, closed, and convex set
$\Gamma\subset\numset{R}^d$ such that
\[
\expt[\varphi(V)]
=
\max_{v\in\Gamma}\varphi(v),
\qquad
\varphi\in\fspacedef(\R^d).
\]
\end{defn}

The maximal distribution satisfies the stability
property
\[
aV+b\bar V\eqdistn(a+b)V,
\qquad a,b\geq0,
\]
where $\bar V$ is a $G$-independent copy of $V$. A representing distributional uncertainty set
for the maximal distribution $\M(\Gamma)$ is
\[
\myset{P}_V
=
\{\delta_v:v\in\Gamma\},
\]
where $\delta_v$ denotes the Dirac measure at $v$.

\begin{defn}[$G$-normal distribution]
\label{defn:G-normal}
Let $0\leq\sdl\leq\sdr<\infty$ and define
$G(a)\coloneqq\frac{1}{2}(\sdr^2a^+-\sdl^2a^-)$ for $a\in\R$.
A random variable $X$ follows the \emph{$G$-normal distribution},
denoted by $X\sim\GN(0,\varI)$, if, for every $\varphi\in\fspacedef(\R)$,
the function $v(t,x)\coloneqq\expt[\varphi(x+\sqrt{t}X)]$
is the unique bounded continuous viscosity solution of the following
parabolic PDE on $[0,\infty)\times\R$:
\begin{equation}
\label{eq:G-heat-eq}
v_t-G(v_{xx})=0,\qquad v|_{t=0}=\varphi.
\end{equation}
\end{defn}

The PDE \ref{eq:G-heat-eq} is called the \emph{$G$-heat equation},
also known as the \emph{Barenblatt equation} when $\sdl>0$.
The $G$-normal distribution satisfies the stability property
\[
aX+b\bar{X}\eqdistn\sqrt{a^2+b^2}\,X,\qquad a,b\geq 0,
\]
where $\bar{X}$ is a $G$-independent copy of $X$.
This follows from the semigroup property of the $G$-heat equation.

A representing distributional uncertainty set for
$\GN(0,\varI)$ is
\begin{equation}
\label{eq:G-normal-uncertainty-set}
\myset{P}_X
=
\left\{
\mathcal{L}\left(
    \int_0^1 \sigma_s\diff B_s
\right):
\sigma\in\myset{A}\sdInt
\right\},
\end{equation}
where $\mathcal{L}(Z)$ denotes the law of a random variable
$Z$ under a classical probability measure,
$B$ is a standard Brownian motion, and
$\myset{A}\sdInt$ is the collection of
$[\sdl,\sdr]$-valued processes adapted to
the filtration generated by $B$; see \cite[Section 3.1]{denis2011function}.
Under our construction \ref{eq:H-L1}, this representation implies
that $|X|^p\in\myset{H}$ for every $p\geq 1$.
In particular, $\expt[X]=-\expt[-X]=0$, with
\emph{variance uncertainty} given by $\varI$,
where $\sdl^2=-\expt[-X^2]$ and $\sdr^2=\expt[X^2]$.

\subsection{The \texorpdfstring{$\M$}{M}-structure}
\label{subsec:M-struct}

We briefly summarize the main setup of the $\M$-structure as formulated
in \cite{li2026mstructure}. Its technical name is the semi-$G$-structure,
originally introduced in \cite{li2021semignormal} and
\cite{li2022statistical}, where further theoretical details can be found.
Here `M' stands
for `maximum', referring to both the maximum operation and the
maximal distribution under sublinear expectations. We focus on the
components needed for later discussions, primarily the $\M$-normal distribution, the $\M$-family, and $\M$-independence. These concepts
will be used in examples and comparisons with the corresponding
$G$-normal distribution and $G$-independence.
For convenience, we adopt a formulation of these concepts in terms of sublinear expectations.

\begin{defn}[$\M$-normal distribution]
\label{defn:M-normal}
Let $\dvarset$ be a nonempty set of covariance matrices,
and let $\Sigma^{1/2}$ denote the symmetric
positive semidefinite square root of $\Sigma$.
A random vector $X:\Omega\to \R^d$ follows the
$\M$-normal distribution $\semiGN(0,\dvarset)$
if, for every $\varphi\in\fspacedef(\mathbb{R}^d)$,
\begin{equation*}
    \expt[\varphi(X)]
    =
    \sup_{\Sigma\in\dvarset}
    \lexpt[\varphi(\Sigma^{1/2}\epsilon)],
    \qquad
    \epsilon\sim\CN(0,I_d).
\end{equation*}
\end{defn}

When $d=1$, with
$\dvarset=\varI$ and
$0\leq\sdl\leq\sdr<\infty$,
$X$ follows the univariate $\M$-normal
distribution $\MN(0,\varI)$.
In this case, for every $\varphi\in\fspacedef(\mathbb{R})$,
\begin{equation}
\label{eq:M-normal-univariate}
    \expt[\varphi(X)]
    =
    \max_{\sigma\in\sdInt}
    \lexpt[\varphi(\sigma\stdrv)],
    \qquad
    \stdrv\sim\CN(0,1).
\end{equation}
A representing distributional uncertainty set for $\MN(0,\varI)$ is
\[
\myset{P}_X
=
\bigl\{
\CN(0,\sigma^2):
\sigma\in\sdInt
\bigr\}.
\]

\begin{rem}[Gaussian mixture representation]
The univariate $\M$-normal distribution also admits
a representation through Gaussian mixtures:
\[
\expt[\varphi(X)]
=
\sup_{\sigma\in\myset{D}\sdInt}
\lexpt[\varphi(\sigma\stdrv)],
\]
where $\myset{D}\sdInt$ is the family of classically distributed
random variables taking values in $\sdInt$,
including constants, and independent of
$\stdrv\sim\CN(0,1)$.
Thus, the supremum in
\ref{eq:M-normal-univariate}
is unchanged when the deterministic scale parameter
is replaced by a random scale.
A similar representation holds in the multivariate case.
\end{rem}

\begin{rem}%
\label{rem:exist-M-normal}
An $\M$-normal random variable can be constructed on a
suitable sublinear expectation space as $X=V\stdrv$,
where $V\sim\Maximal\sdInt$,
$\stdrv\sim\CN(0,1)$, and $V\seqind\stdrv$.
Indeed, for any $\varphi\in\fspacedef(\mathbb{R})$, let
\[
H(v)\coloneqq
\expt[\varphi(v\stdrv)]
=\lexpt[\varphi(v\stdrv)].
\]
By the independence of $\stdrv$ from $V$,
\begin{align*}
\expt[\varphi(X)]
&=\expt\bigl[
    \expt[\varphi(v\stdrv)]_{v=V}
  \bigr]
=\expt[H(V)]\\
&=\max_{v\in\sdInt}H(v)
=\max_{v\in\sdInt}
    \lexpt[\varphi(v\stdrv)],
\end{align*}
which agrees with \ref{eq:M-normal-univariate}.
An analogous construction applies to the multivariate
$\M$-normal distribution and we omit the details.
\end{rem}

The $\M$-normal distribution arises as
the limiting distribution in the central limit theorem
under $\M$-independence for certain classes of
random variables admitting $\M$-family representations.
We next introduce the notions of $\M$-family representation and $\M$-independence.

\begin{defn}[$\M$-family]
\label{defn:M-family}
A random vector $X:\Omega \to \R^d$ is said to admit an
\emph{$\M$-family representation} if there exist
a nonempty set $\mpars\subset\R^m$,
an $n$-dimensional
classically distributed random vector $\eta$ with law
$\lprob_\eta$, and a Borel measurable function
$f:\mpars\times\R^n\to\R^d$ such that, for every
$\varphi\in\fspacedef(\R^d)$,
\begin{equation}
\label{eq:M-family}
\expt[\varphi(X)]
=
\sup_{\mpar\in\mpars}
\lexpt[\varphi(f(\mpar,\eta))].
\end{equation}
In this case, we also say that $X$ follows an
\emph{$\M$-distribution} and write
$X\sim\Mfamily{f}{\mpars}{\lprob_\eta}$.
\end{defn}

\begin{rem}[Existence of $\M$-distributions]
\label{rem:exist-M-family}
An $\M$-distribution can always be constructed under suitable sublinear expectations.
Indeed, on the canonical space $\Omega=\mathbb R^d$ equipped with its Borel $\sigma$-algebra,
the coordinate random vector $X(\omega)=\omega$ follows
$\Mfamily{f}{\mpars}{\lprob_\eta}$ under the sublinear
expectation associated with
$
\myset{Q}
=
\bigl\{
\lprob_{f(\lambda,\eta)}:\lambda\in\mpars
\bigr\}.
$

A more explicit construction, analogous to
\ref{rem:exist-M-normal}, is obtained on the product
space $\Omega=\mpars\times\mathbb R^n$, equipped with its Borel $\sigma$-algebra, with the
family of probability measures
\[
\myset{P}
=
\bigl\{
\delta_\lambda\otimes\lprob_\eta:
\lambda\in\mpars
\bigr\}.
\]
Let $M(\lambda,z)=\lambda$ and $\eta(\lambda,z)=z$
be the coordinate random vectors.
Under the associated sublinear expectation,
$\eta$ is classically distributed with law $\lprob_\eta$,
and $X=f(M,\eta)$ satisfies
\[
\expt[\varphi(X)]
=
\sup_{\lambda\in\mpars}
\int_{\mathbb R^n}
\varphi(f(\lambda,z))\,\lprob_\eta(\mathrm dz)
=
\sup_{\lambda\in\mpars}
\lexpt[\varphi(f(\lambda,\eta))],
\]
for every $\varphi\in\fspacedef(\mathbb R^d)$.
Thus, $X$ follows $\Mfamily{f}{\mpars}{\lprob_\eta}$.
The product construction also gives $M\seqind\eta$.
Furthermore, when $\mpars$ is bounded, closed, and
convex, we have $M\sim\Maximal(\mpars)$ by definition.
\end{rem}

The $\M$-family representation gives a constructive way to describe distributional uncertainty under sublinear expectations. We illustrate it with the
$\M$-Bernoulli distribution.

\begin{eg}[$\M$-Bernoulli distribution]
\label{eg:M-Bern}
Let $0\leq\underline p\leq\overline p\leq1$,
$\Lambda=\intvlfp{p}$, $\eta\sim\distname{Unif}(0,1)$, and
$f(\lambda,\eta)=\ind{\eta<\lambda}$. Since
$f(\lambda,\eta)\sim\distname{Bern}(\lambda)$, the associated
$\M$-family representation \ref{eq:M-family} is
\[
\expt[\varphi(X)]
=\sup_{\lambda\in\intvlfp{p}}
 \bigl\{(1-\lambda)\varphi(0)+\lambda\varphi(1)\bigr\},
\qquad \varphi\in C_{\mathrm{b.Lip}}(\mathbb R).
\]
We call this the $\M$-Bernoulli distribution with parameter
interval $\intvlfp{p}$. Its distributional uncertainty can be represented by
\begin{equation*}
\bigl\{\distname{Bern}(\lambda):
       \lambda\in\intvlfp{p}\bigr\}.
\end{equation*}
\end{eg}

Further examples of $\M$-distributions can be found in
\cite[Example 2.2.4]{li2022statistical} and
\cite[Example 4.1]{li2026mstructure}.

\begin{defn}[$\M$-independence]
\label{defn:M-indep}
Let $X\sim\Mfamily{f}{\mpars_1}{\lprob_\xi}$ and
$Y\sim\Mfamily{g}{\mpars_2}{\lprob_\eta}$.
We say that
$X$ and $Y$ are $\M$-independent if, for every
$\varphi\in\fspacedef$,
\begin{equation}
\label{eq:M-independence}
    \expt[\varphi(X,Y)]
    =
    \sup_{(\mpar_1,\mpar_2)\in\mpars_1\times\mpars_2}
    \lexpt\!\left[
        \varphi\bigl(
            f(\mpar_1,\xi),
            g(\mpar_2,\eta)
        \bigr)
    \right],
\end{equation}
where $\xi$ and $\eta$ are independent under the classical expectation $\lexpt$.
\end{defn}

\begin{rem}
The $\M$-independence relation can be constructed through
suitable sequential independence structures under sublinear expectations.
To illustrate this, consider two $\M$-normal random variables
$X=V_1\xi$ and $Y=V_2\eta$, as in \ref{rem:exist-M-normal},
where $V_1$ and $V_2$ are maximally distributed over
bounded intervals in $[0,\infty)$, and
$\xi$ and $\eta$ are standard normally distributed.

The sequential independence structure
$
V_1\seqind V_2\seqind\xi\seqind\eta
$
yields $\M$-independence between $X$ and $Y$.
The order within $(V_1,V_2)$ and within $(\xi,\eta)$
can be interchanged.
By contrast, the ordering
$
V_1\seqind\xi\seqind V_2\seqind\eta
$
yields $G$-independence $X\seqind Y$.
For further details, see
\cite[Section 2.1.6]{li2022statistical}
and \cite[Section 3.3]{li2026mstructure}.
\end{rem}

The $\M$-independence relation also provides a
direct connection between univariate and multivariate
$\M$-normal distributions.
Suppose $W_i\sim\semiGN(0,[\sdl^2,\sdr^2])$,
$i=1,\ldots,d$, are $\M$-independent.
Then
\[
    (W_1,\ldots,W_d)
    \sim
    \semiGN(0,\dvarset_d),
\]
where
\[
    \dvarset_d
    \coloneqq
    \left\{
        \operatorname{diag}(\sigma_1^2,\ldots,\sigma_d^2):
        \sigma_i\in[\sdl,\sdr],\ i=1,\ldots,d
    \right\}.
\]
In contrast, this univariate--multivariate
relationship does not hold in general for
$G$-normal random variables under
$G$-independence; see \cite{bayraktar2015normal}.

These two notions of independence have their own meanings
and roles in the study of distributional uncertainty.
Intuitively, $\M$-independence is suitable for situations
with symmetric or nondirectional uncertainty structures
in both spatial and temporal settings, whereas
$G$-independence is particularly suitable for directional
uncertainty structures, especially in temporal settings.
Further discussions and intuitive explanations can be found
in Section~5 of \citet{li2026mstructure} and
Section~2.3 of \citet{li2022statistical}.

\subsection{Extension of test function spaces}
\label{subsec:test-fn-space}

The definitions of distribution and independence
in the preceding section use the test-function
class $\fspacedef$.
However, common algebraic operations, such as
addition and product, involve functions
like $x+y$ and $xy$ that do not belong to this class.
In this subsection, we extend these notions to
functions in $\fspace$ with certain polynomial
growth under suitable integrability conditions.
The proofs are provided in \ref{subsec:pf-test-fn-space}.

Throughout this subsection, let $p\geq1$ be an integer.
We say
$\varphi\in\fspace(\R^d)$ satisfies
the polynomial-growth Lipschitz condition of growth order $p$
if
there exists $C_\varphi>0$ such that
\begin{equation}
\label{eq:poly-growth-lip}
|\varphi(x)-\varphi(y)|
\leq C_\varphi
(1+|x|^{p-1}+|y|^{p-1})|x-y|,
\qquad x,y\in\mathbb{R}^d.
\end{equation}
In particular, $|\varphi(x)|\leq C(1+|x|^p)$
for some $C>0$.

\begin{defn}
\label{def:condition-integrability}
We say that a random vector $Z:\Omega\to\R^d$
satisfies the
\emph{$p$th-order tail integrability condition} if
\begin{equation}
\label{eq:condition-tail-integrability}
\abs{Z}^p\in\myset{H}
\quad\text{and}\quad
\lim_{\alpha\to\infty}
\expt\bigl[(\abs{Z}^p-\alpha)^+\bigr]=0.
\end{equation}
\end{defn}

Under our construction \ref{eq:H-L1} of $\myset{H}$, with $p\geq 1$,
the condition $\abs{Z}^p\in\myset{H}$ implies
$Z\in\myset{H}^d$.
Moreover, the growth bound on $\varphi$ ensures that
$\varphi(Z)\in\myset{H}$ whenever
$\abs{Z}^p\in\myset{H}$.

\begin{rem}
The above condition is related to
uniform integrability conditions used in limit
theorems under sublinear expectations; see,
for example, \cite{zhang2016rosenthal}.
It is also related to the characterization of
$\mathbb{L}_b^p$ in
\cite[Proposition 18]{denis2011function}.
Under the representation \ref{eq:expt-represent},
the condition is equivalent to
\[
\lim_{\alpha\to\infty}
\sup_{\theta\in\Theta}
\lexpt_\theta\bigl[
\abs{Z}^p
\ind{\abs{Z}^p>\alpha}
\bigr]=0,
\]
which is the uniform integrability condition
for $\abs{Z}^p$ across the family of probability measures
$\myset{P}$.
A sufficient condition is
$\sup_{\theta\in\Theta}
\lexpt_\theta[\abs{Z}^{p+\epsilon}]<\infty$
for some $\epsilon>0$.
\end{rem}

\begin{thm}[Identical distribution]
\label{thm:ext-fn-sp-eqdistn}
Suppose $X$ and $Y$ are random vectors under
$\expt_1$ and $\expt_2$, respectively,
satisfying the $p$th-order tail integrability condition.
If $X\eqdistn Y$, then
\[
\expt_1[\varphi(X)]
=
\expt_2[\varphi(Y)]
\]
for any $\varphi\in\fspace$ satisfying
\ref{eq:poly-growth-lip} of growth order $p$.
\end{thm}

\begin{thm}[$G$-independence]
\label{thm:ext-fn-sp-G-indep}Suppose $X$ and $Y$ satisfy the $p$th-order
tail integrability condition. If $X\seqind Y$, then
\[
\expt[\varphi(X,Y)]=\expt[\expt[\varphi(x,Y)]_{x=X}]
\]
for any $\varphi\in\fspace$ satisfying
\ref{eq:poly-growth-lip} of growth order $p$.
\end{thm}

The extension also applies to the notions
under the $\M$-structure.

\begin{thm}[$\M$-family]
\label{thm:ext-fn-sp-M-family}
Suppose $X$ admits an $\M$-family representation
and satisfies the $p$th-order tail
integrability condition.
Then the representation \ref{eq:M-family}
holds for any $\varphi\in\fspace$
satisfying \ref{eq:poly-growth-lip} of growth order $p$.
\end{thm}

\begin{thm}[$\M$-independence]
\label{thm:ext-fn-sp-M-indep}
Suppose $X$ and $Y$ are $\M$-independent
and satisfy the $p$th-order tail
integrability condition.
Then the independence relation
\ref{eq:M-independence} holds for any
$\varphi\in\fspace$ satisfying
\ref{eq:poly-growth-lip} of growth order $p$.
\end{thm}

\section{Ambiguity operator}
\label{sec:amb}

In what follows, we present the main definitions and results primarily for real-valued random variables, with extensions to random vectors considered where appropriate.

\subsection{Definition and basic properties}

Under the distributional uncertainty set $\myset{P}_X$
defined in \ref{eq:set-P-X}, the range of possible
expectations of $X$ is given by
\[
\sup_{\theta\in\Theta}\lexpt_\theta[X]
-
\inf_{\theta\in\Theta}\lexpt_\theta[X]
= \expt[X]-(-\expt[-X]) =
\expt[X]+\expt[-X].
\]
This motivates the following definition of the
\emph{ambiguity width}.

\begin{defn}
\label{def:amb}
Let $\expt$ be a sublinear expectation on $\myset{H}$.
The \emph{ambiguity width} of a random variable
$X\in\myset{H}$, denoted by $\amb[X]$, is defined as
\[
\amb[X]\coloneqq\expt[X]+\expt[-X].
\]
\end{defn}

Here is a list of properties related to the operator $\amb$.
\begin{enumerate}
\item Non-negativity: $\amb[X]\geq0,$ because $\expt[X]\geq-\expt[-X]$.
\item Subadditivity: $\amb[X+Y]\leq\amb[X]+\amb[Y]$, since
\begin{align*}
\amb[X+Y] & =\expt[X+Y]+\expt[-X-Y]\\
 & \leq\expt[X]+\expt[Y]+\expt[-X]+\expt[-Y]\\
 & =\amb[X]+\amb[Y].
\end{align*}
\item Positive homogeneity: for $\lambda\geq0$, $\amb[\lambda X]=\lambda\amb[X]$,
since
\begin{align*}
\amb[\lambda X] & =\expt[\lambda X]+\expt[\lambda(-X)]\\
 & =\lambda\expt[X]+\lambda\expt[-X]\\
 & =\lambda\amb[X].
\end{align*}
\item Translation invariance: adding a constant does not change the degree
of ambiguity. For any $X\in\myset{H}$ and $c\in\R$,
\[
\amb[X+c]=\amb[X].
\]
In particular, taking $X=0$ gives
$
\amb[c]=0,
$
so every constant has zero ambiguity.
\item All classical distributions have zero ambiguity: if $\myset{P}_{X}$ is a singleton, i.e.  $\myset{P}_{X}=\{\lprob_{0}^X\}$,
we have
\begin{align*}
\amb[X] & =\sup_{\theta\in\Theta}\lexpt_{\theta}[X]-\inf_{\theta\in\Theta}\lexpt_{\theta}[X]\\
 & =\lexpt_{\lprob_{0}}[X]-\lexpt_{\lprob_{0}}[X]=0.
\end{align*}
\end{enumerate}
\begin{rem}
Subadditivity and positive homogeneity imply \textbf{convexity}: for
any $\lambda\in[0,1]$,
\begin{align*}
\amb[\lambda X+(1-\lambda)Y] & \leq\amb[\lambda X]+\amb[(1-\lambda)Y]\\
 & =\lambda\amb[X]+(1-\lambda)\amb[Y].
\end{align*}
\end{rem}

\begin{rem}
The ambiguity operator should be distinguished from several familiar
functionals. In particular, it is not a sublinear expectation. First,
for any constant $c\in\R$, we have $\amb[c]=0$, so the ambiguity
operator is not constant preserving. Second, it is not monotone. Let
$\delta_x$ denote the Dirac measure at $x\in\R$ and consider
$\myset{P}_X=\{\delta_x:x\in[0,1]\}$. If $Y=2$, then $X<Y$, whereas
$\amb[X]=1>0=\amb[Y]$.

Similarly, although $\amb[X]$ quantifies a form of uncertainty
associated with $X$, it is not a monetary risk measure in the usual
sense, since monotonicity is one of the defining properties of such
risk measures.
\end{rem}

\begin{rem}[Ambiguity operator beyond sublinear expectations]
\label{rem:convex-nonlinear-expt}
The ambiguity operator can also be defined in a more general setting.
If we start from a given set $\Omega$ and a linear space $\myset{H}$ (as described in \ref{rem:setup-functional}),
and consider a nonlinear expectation $\expt$ (satisfying only monotonicity
and constant preservation), we can still define
\[
    \amb[X]\coloneqq \expt[X]+\expt[-X].
\]
Additional structural conditions are generally needed, however, for
the resulting operator to retain properties analogous to those established
here. One may therefore consider more restricted classes of nonlinear
expectations, such as nonlinear expectations dominated by a sublinear expectation, or further convex expectations under suitable conditions.
In this paper, we restrict our attention to sublinear expectations.
\end{rem}

\subsection{Ambiguity under algebraic operations}
\label{sec:amb-algebra}

We next examine how ambiguity behaves under scaling, addition,
and products. The results quantify certain departures from
linearity and identify conditions under which linear expectation identities are recovered.
For products, we also examine the role of independence,
highlighting the distinction between $G$-independence
and $\M$-independence.

\subsubsection{Scaling.}

Recall that a sublinear expectation is positively homogeneous:
\[
\expt[\lambda X]=\lambda\expt[X],
\qquad \lambda\geq 0.
\]
Unlike a linear expectation, this relation does not generally
extend to negative scalars. Indeed, for $\lambda<0$,
positive homogeneity gives
$
\expt[\lambda X]=(-\lambda)\expt[-X].
$
Let $\lambda^{+}=\max\{\lambda,0\}$ and
$\lambda^{-}=\max\{-\lambda,0\}$ denote
the positive and negative parts of $\lambda$, respectively.
Combining the two cases yields
\begin{equation}
\label{eq:expt-scale}
\expt[\lambda X]
=
\lambda^{+}\expt[X]+\lambda^{-}\expt[-X],
\qquad \lambda\in\R.
\end{equation}
The ambiguity operator allows us to express this
scaling relation in a form that makes the deviation
from full homogeneity explicit.

\begin{prop}[Scaling under sublinear expectation]
\label{prop:expt-scaling}
For any $\lambda\in\R$,
\[
\expt[\lambda X]
=
\lambda\expt[X]+\lambda^{-}\amb[X].
\]
\end{prop}

\begin{proof}
By \ref{eq:expt-scale},
\begin{align*}
\expt[\lambda X]
&=(\lambda^{+}-\lambda^{-})\expt[X]
  +\lambda^{-}\bigl(\expt[X]+\expt[-X]\bigr)\\
&=\lambda\expt[X]+\lambda^{-}\amb[X].
\qedhere
\end{align*}
\end{proof}

\begin{rem}
\ref{prop:expt-scaling} quantifies the departure
from full homogeneity under sublinear expectation:
for any $\lambda<0$, the deviation is
$\abs{\lambda}\amb[X]$.
Consequently, full homogeneity holds for $X$
if and only if $\amb[X]=0$.
\end{rem}

While the scaling behavior of a sublinear expectation
depends on the sign of the scalar, the ambiguity
operator itself is absolutely homogeneous.

\begin{prop}[Absolute homogeneity]
\label{prop:amb-scaling}
For any $\lambda\in\R$,
\[
\amb[\lambda X]=\abs{\lambda}\amb[X].
\]
\end{prop}

\begin{proof}
By \ref{prop:expt-scaling},
\begin{align*}
\amb[\lambda X]
&=\expt[\lambda X]+\expt[-\lambda X]\\
&=\lambda^{-}\amb[X]
  +(-\lambda)^{-}\amb[X]\\
&=(\lambda^{-}+\lambda^{+})\amb[X]\\
&=\abs{\lambda}\amb[X].
\qedhere
\end{align*}
\end{proof}

Hence, scaling affects ambiguity only through
the magnitude of the scaling factor. In particular,
changing the sign of a random variable does not
change its ambiguity width.

\begin{rem}
\label{rem:amb-as-seminorm}
Together with non-negativity and subadditivity,
\ref{prop:amb-scaling} shows that $\amb$ defines
a \emph{seminorm} on $\myset{H}$: it satisfies the usual properties
of a norm except that it may vanish for nonzero elements.
We further investigate this aspect
in \ref{subsec:amb-null-space}.
\end{rem}

\subsubsection{Addition.}

A fundamental distinction between linear and sublinear
expectations is that the latter are generally subadditive
rather than additive.
To quantify this difference, define
the subadditivity gap by
\[
\Delta(X,Y)
:=
\expt[X]+\expt[Y]-\expt[X+Y].
\]
The ambiguity operator provides a sharp upper bound
on this gap.

\begin{prop}[Subadditivity gap]
\label{prop:expt-addition}
For any $X,Y\in\myset{H}$,
\[
0\leq\Delta(X,Y)
\leq\min\{\amb[X],\amb[Y]\}.
\]
\end{prop}

\begin{proof}
The lower bound follows from subadditivity.
Moreover,
\[
\expt[Y]
=
\expt[(X+Y)+(-X)]
\leq\expt[X+Y]+\expt[-X].
\]
Consequently,
\[
\Delta(X,Y)
\leq\expt[X]+\expt[-X]
=\amb[X].
\]
Interchanging $X$ and $Y$ gives
$\Delta(X,Y)\leq\amb[Y]$.
\end{proof}

\begin{rem}
The upper bound in \ref{prop:expt-addition}
is sharp. Indeed, taking $Y=-X$ yields
\[
\Delta(X,-X)
=\expt[X]+\expt[-X]
=\amb[X]
=\min\{\amb[X],\amb[-X]\}.
\]
In other words, the ambiguity operator itself can be viewed
as the subadditivity gap for a random variable
and its negative.
More generally, \ref{prop:expt-addition} provides
a quantitative bound on the departure from additivity:
the gap cannot exceed the ambiguity of either
random variable.
\end{rem}

\begin{rem}
\label{rem:linear-E-zero-amb-Y}
As a special case of \ref{prop:expt-addition},
if $\amb[Y]=0$, then additivity holds:
\begin{equation*}
\expt[X+Y]=\expt[X]+\expt[Y].
\end{equation*}
Furthermore, for any $\lambda\in\R$,
we have $\amb[\lambda Y]=\abs{\lambda}\amb[Y]=0$
and
$\expt[\lambda Y]=\lambda\expt[Y]$
by \ref{prop:expt-scaling}.
Hence,
\[
\expt[X+\lambda Y]
=\expt[X]+\expt[\lambda Y]
=\expt[X]+\lambda\expt[Y],
\qquad \lambda\in\R.
\]
This recovers a standard property of sublinear expectations
(see \cite{peng2019nonlinear}, Proposition~1.3.7):
linearity is retained along directions of zero ambiguity.
\end{rem}

We next examine how ambiguity itself behaves under addition. By definition
of subadditivity gap, we have
\begin{equation}
	\Delta(X,Y)+\Delta(-X,-Y)=\amb[X]+\amb[Y]-\amb[X+Y].
	\label{eq:amb-add-gap}
\end{equation}
Since both gaps are non-negative, we have
\[
\amb[X+Y]=\amb[X]+\amb[Y]
\]
if and only if $\Delta(X,Y)=\Delta(-X,-Y)=0$.

In particular, if $\amb[Y]=0$, then
$\amb[-Y]=0$.
By \ref{prop:expt-addition}, both
$\Delta(X,Y)$ and $\Delta(-X,-Y)$ vanish.
Thus, \ref{eq:amb-add-gap} yields the following result.

\begin{prop}[Addition with one zero-ambiguity object]
\label{prop:amb-sum-2}
If $\amb[Y]=0$, then
\[
\amb[X+Y]=\amb[X].
\]
\end{prop}

Another important case of ambiguity additivity arises
under independence.
We next examine the addition of ambiguity under
$G$- and $\M$-independence.
Throughout, we assume that $X$ and $Y$ satisfy
the first-order tail integrability condition
\ref{eq:condition-tail-integrability},
which ensures that the independence identities
extend to $\varphi(x,y)=ax+by$ for all $a,b\in\R$.

\begin{prop}[Addition under $G$-independence]
\label{prop:amb-sum}
If $X\seqind Y$, then
\[
\amb(X+Y)=\amb(X)+\amb(Y).
\]
\end{prop}

\begin{proof}
By $X\seqind Y$ and constant preservation,
\[
\expt[X+Y]
=
\expt[(\expt[x+Y])_{x=X}]
=
\expt[X+\expt[Y]]
=
\expt[X]+\expt[Y].
\]
Thus, $\Delta(X,Y)=0$.
Similarly, $-X\seqind -Y$ implies $\Delta(-X,-Y)=0$.
The result follows from \ref{eq:amb-add-gap}.
\end{proof}

Suppose that $X$ and $Y$ admit $\M$-family
representations (\ref{defn:M-family})
\begin{equation}
X\sim\Mfamily{f}{\mpars_1}{\lprob_\xi},
\qquad
Y\sim\Mfamily{g}{\mpars_2}{\lprob_\eta}.
\label{eq:XY-M-family}
\end{equation}
Recall that under $\M$-independence
(\ref{defn:M-indep}), their joint distribution
satisfies
\[
\expt[\varphi(X,Y)]
=
\sup_{(\mpar_1,\mpar_2)\in\mpars_1\times\mpars_2}
\lexpt\bigl[
\varphi(f(\mpar_1,\xi),g(\mpar_2,\eta))
\bigr]
\]
for every $\varphi\in\fspacedef$.

\begin{prop}[Addition under $\M$-independence]
\label{prop:amb-M-add}
If $X$ and $Y$ are $\M$-independent, then
\[
\amb(X+Y)=\amb(X)+\amb(Y).
\]
\end{prop}

\begin{proof}
By $\M$-independence and the linearity of
classical expectation,
\begin{align*}
\expt[X+Y]
&=
\sup_{(\mpar_1,\mpar_2)\in\mpars_1\times\mpars_2}
\left(
\lexpt[f(\mpar_1,\xi)]
+
\lexpt[g(\mpar_2,\eta)]
\right)\\
&=
\sup_{\mpar_1\in\mpars_1}
\lexpt[f(\mpar_1,\xi)]
+
\sup_{\mpar_2\in\mpars_2}
\lexpt[g(\mpar_2,\eta)]\\
&=\expt[X]+\expt[Y].
\end{align*}
Hence, $\Delta(X,Y)=0$.
The same argument applied to $-X$ and $-Y$
gives $\Delta(-X,-Y)=0$.
The result follows from \ref{eq:amb-add-gap}.
\end{proof}

\subsubsection{Product.}
\label{subsec:Product}

We study the ambiguity of products under independence.
Throughout this subsection, we assume that $X$ and $Y$
satisfy the second-order tail integrability condition
\ref{eq:condition-tail-integrability},
so that the independence identities extend to
$\varphi(x,y)=xy$.

We first establish the following auxiliary lemma.

\begin{lem}
\label{lem:amb-pos-neg}
If $\amb[X]=0$, then
$
\expt[X^{+}]+\expt[X^{-}]
=\expt[\abs{X}].
$
\end{lem}

\begin{proof}
Since $\amb[X]=0$, we also have $\amb[-X]=0$.
Applying \ref{prop:expt-addition} to the pairs
$(\abs{X},X)$ and $(\abs{X},-X)$,
and using positive homogeneity, we obtain
\[
\expt[X^+]+\expt[X^-]
=\frac12\expt[\abs{X}+X]+\frac12\expt[\abs{X}-X]
=\expt[\abs{X}]+\frac12\amb[X]
=\expt[\abs{X}]. \qedhere
\]
\end{proof}

We next examine the ambiguity width of the product $XY$ under
$G$-independence. Recall that $X\seqind Y$ means that $Y$ is
$G$-independent of $X$.
We start from a simple situation where one of $X$ and $Y$ has zero ambiguity in the mean.

\begin{prop}[Product under zero ambiguity and $G$-independence]
\label{thm:amb-prod-0}
Suppose $X\seqind Y$. Then:
\begin{enumerate}
\item If $\amb[Y]=0$,
\begin{equation}
\label{eq:amb-prod-Y-zero}
\amb[XY]=\amb\bigl[\expt[Y]\cdot X\bigr]=\abs{\expt[Y]}\amb[X].
\end{equation}
\item If $\amb[X]=0$,
\begin{equation}
\label{eq:amb-prod-X-zero}
\amb[XY]=\amb[\expt[\abs{X}]\cdot Y]=\expt[\abs{X}]\amb[Y].
\end{equation}
\end{enumerate}
\end{prop}

\begin{rem}
\ref{thm:amb-prod} reflects the asymmetry of the $G$-independence from the perspective of ambiguity: $X$ and $Y$ play
different roles in the relation $X\seqind Y$. In particular, in \ref{eq:amb-prod-Y-zero},
$\expt[Y]$ acts as the scaling factor in \ref{prop:amb-scaling}.
\end{rem}

\ref{thm:amb-prod-0} is a special case of the following general product formula. %

\begin{thm}[Product under $G$-independence]
\label{thm:amb-prod}
Suppose $X\seqind Y$. With $\mylower{\mu}_Y\coloneqq-\expt[-Y]$,
\begin{equation}
\label{eq:thm-amb-prod-form}
\amb[XY]
=\expt[X^{+}\amb[Y]+X\mylower{\mu}_{Y}]
+\expt[X^{-}\amb[Y]-X\mylower{\mu}_{Y}].
\end{equation}
Moreover, the following approximation bound holds:
\begin{equation}
\label{ineq:amb-prod-approx}
\bigl|\amb[XY]
-\amb[Y](\expt[X^{+}]+\expt[X^{-}])\bigr|
\leq\abs{\mylower{\mu}_{Y}}\amb[X].
\end{equation}
We also have the lower bound
\begin{equation}
\label{ineq:amb-prod-lower}
\amb[XY]\geq\expt[|X|]\amb[Y].
\end{equation}
\end{thm}

Proofs of \ref{thm:amb-prod-0} and \ref{thm:amb-prod}, given in \ref{sec:pf}, follow from a closer examination of how the order of $G$-independence between $X$ and $Y$ affects $\expt[XY]$.

\begin{rem}
If $\amb[X]=0$, then by
\ref{ineq:amb-prod-approx} in \ref{thm:amb-prod}
and \ref{lem:amb-pos-neg},
\[
\amb[XY]
=
\amb[Y]\bigl(\expt[X^{+}]+\expt[X^{-}]\bigr)
=
\expt[\abs{X}]\amb[Y].
\]
This recovers \ref{eq:amb-prod-X-zero} in
\ref{thm:amb-prod-0} and attains the lower bound
in \ref{ineq:amb-prod-lower}.
\end{rem}

We next consider the ambiguity width of products under
$\M$-independence, for which an explicit formula is available.

Suppose that $X$ and $Y$ admit the $\M$-family representations
in \ref{eq:XY-M-family}. Let
\[
(a,b)\coloneqq (-\expt[-X],\expt[X]),
\qquad
(c,d)\coloneqq (-\expt[-Y],\expt[Y]).
\]

\begin{prop}[Product under $\M$-independence]
\label{prop:amb-M-product}
If $X$ and $Y$ are $\M$-independent, then
\[
\amb(XY)
=
\max\{ac,ad,bc,bd\}
-
\min\{ac,ad,bc,bd\}.
\]
\end{prop}

\begin{proof}
By $\M$-independence and the independence of $\xi$ and $\eta$
under classical expectation,
\begin{align*}
\expt[XY]
&=
\sup_{(\mpar_1,\mpar_2)\in\mpars_1\times\mpars_2}
\lexpt[f(\mpar_1,\xi)]
\lexpt[g(\mpar_2,\eta)]\\
&=\max\{ac,ad,bc,bd\}.
\end{align*}
Similarly,
$-\expt[-XY]=\min\{ac,ad,bc,bd\}$,
which gives the result by definition.
\end{proof}

Next, we consider the special case where one factor has zero ambiguity.

\begin{cor}
\label{cor:amb-M-product-zero}
Suppose that $X$ and $Y$ are $\M$-independent.
If $\amb(Y)=0$, then
\[
\amb(XY)=|\expt[Y]|\amb(X).
\]
Similarly, if $\amb(X)=0$, then
$
\amb(XY)=|\expt[X]|\amb(Y).
$
\end{cor}

\begin{proof}
If $\amb(Y)=0$, then $c=d=\expt[Y]$.
By \ref{prop:amb-M-product},
\[
\amb(XY)
=
|\expt[Y]|(b-a)
=
|\expt[Y]|\amb(X).
\]
The second identity follows by symmetry. \qedhere
\end{proof}

\begin{rem}
The preceding result highlights a distinction between
$\M$-independence and $G$-independence.
Under $\M$-independence, the product formulas are symmetric
in $X$ and $Y$, whereas under $G$-independence
(\ref{thm:amb-prod-0}), they generally depend on the
direction of independence.
Thus, the ambiguity width provides a direct way to
compare these two independence structures.
\end{rem}

\begin{rem}[Expectation intervals under $\M$-independence]
\label{rem:exp-intvl-M-indep}
For a random variable $X$, define its expectation interval by
\[
I_X\coloneqq[-\expt[-X],\expt[X]].
\]
Under $\M$-independence, the preceding addition and
product results yield
\[
I_{X+Y}=I_X+I_Y,
\qquad
I_{XY}=I_X\cdot I_Y,
\]
where the right-hand sides denote the sum and product
of real intervals, respectively.
Thus, expectation intervals follow the usual rules
of interval arithmetic, and the ambiguity width
is the length of the resulting interval.
\end{rem}

\subsection{Representation}
\label{subsec:represent}

The ambiguity operator admits the following
representation in terms of differences of
linear expectations.

\begin{thm}%
\label{thm:represent-amb}
Let $(\Omega,\myset{H},\expt)$ be a sublinear
expectation space with the representation
\begin{equation}
\label{eq:expt-represent-thm}
    \expt[X]
    =\sup_{\theta\in\Theta}\lexpt_\theta[X],
    \qquad X\in\myset{H},
\end{equation}
where $\{\lexpt_\theta:\theta\in\Theta\}$
is a family of linear expectations.
Then, for every $X\in\myset{H}$,
\begin{equation}
\label{eq:amb-represent}
    \amb[X]
    =\sup_{(\theta,\theta')\in\Theta^2}
    \left(
        \lexpt_\theta[X]-\lexpt_{\theta'}[X]
    \right).
\end{equation}
Moreover, the family of linear expectations can
be enlarged so that the supremum is attained
for every $X\in\myset{H}$.
\end{thm}

\begin{proof}
The first representation follows from
\[
\amb[X]=\expt[X]+\expt[-X]
=\sup_{(\theta,\theta')\in\Theta^2}
\left(\lexpt_\theta[X]-\lexpt_{\theta'}[X]\right).
\]

For the second assertion, let $\mathcal Q$ be the family
of \emph{all} linear expectations $L$ dominated by $\expt$,
i.e. $L[Y]\leq\expt[Y]$ for all $Y\in\myset{H}$.
By Theorem~1.2.1 of \cite{peng2019nonlinear},
$\expt[X]=\max_{L\in\mathcal Q}L[X]$.
Hence,
$
\amb[X]
=\max_{L,L'\in\mathcal Q}
\left(L[X]-L'[X]\right).
$
\end{proof}

\begin{rem}
In \ref{eq:amb-represent}, let
$\Gamma=\Theta^2$ and, for
$\gamma=(\theta,\theta')\in\Gamma$, define
\[
A_\gamma[X]
\coloneqq \lexpt_\theta[X]-\lexpt_{\theta'}[X].
\]
Each $A_\gamma$ is a linear functional, and
$\amb[X]=\sup_{\gamma\in\Gamma}A_\gamma[X]$.
Since $\Gamma$ contains both $(\theta,\theta')$
and $(\theta',\theta)$, we also have
\begin{equation}
\amb[X]
=\sup_{(\theta,\theta')\in\Theta^2}
\abs{\lexpt_\theta[X]-\lexpt_{\theta'}[X]}.
\label{eq:amb-repr-abs}
\end{equation}
This representation provides a useful connection
to probability metrics, as discussed in
\ref{subsec:stats-distance}.
\end{rem}

The distributional uncertainty of $X$ under a sublinear expectation is
closely related to its behavior under various test functions $\varphi$ given $\varphi(X)\in \myset{H}$. Accordingly,
one important focus in the remainder of the paper is to study the ambiguity
width of $\varphi(X)$. We conclude this section with a geometric
representation of $\amb[\varphi(X)]$ in terms of support functions, which
also provides useful intuition for the developments in subsequent sections.

\begin{rem}%
\label{rem:amb-test-fn-support}
The support function viewpoint provides a geometric
interpretation of $\amb[\varphi(X)]$.
Using the duality pairing
\[
    \langle \mu,\varphi\rangle
    \coloneqq \int \varphi\diff\mu,
\]
the representation \ref{eq:expt-represent-thm} of the sublinear expectation
can be written as
\[
    \expt[\varphi(X)]
    =
    \sup_{\mu\in\myset{P}_X}
    \langle\mu,\varphi\rangle
    =
    h_{\myset{P}_X}(\varphi),
\]
where $h_{\myset{P}_X}$ denotes the support function of
$\myset{P}_X$ with respect to this pairing
(see \cite{schneider1993convex} for background on support functions).
A support function is unchanged upon taking the closed convex hull,
where closure is understood with respect to the topology induced by
integration against the admissible test functions. Thus, the sublinear
expectation depends only on the closed convex hull of $\myset{P}_X$.
Consequently,
\begin{equation}
\begin{aligned}
\amb[\varphi(X)]
&=
h_{\myset{P}_X}(\varphi)
+h_{\myset{P}_X}(-\varphi)\\
&=
\sup_{\mu,\nu\in\myset{P}_X}
\langle\mu-\nu,\varphi\rangle
=
h_{\myset{P}_X-\myset{P}_X}(\varphi).
\end{aligned}
\label{eq:amb-test-fn-support}
\end{equation}
Thus, $\amb[\varphi(X)]$ can be viewed as
the \emph{directional width} of $\myset{P}_X$
in the direction determined by $\varphi$,
or, equivalently, as the range of the functional
$\mu\mapsto\int\varphi\,d\mu$ over $\myset{P}_X$.
This directional-width interpretation is illustrated in
\ref{fig:ambiguity-directional-width}.
For a finite state space with $\varphi(x)=x$,
this reduces to the familiar geometric interpretation
for a set of probability vectors in the context
of upper previsions \cite{chambers2007degree}.

The last identity in \ref{eq:amb-test-fn-support}
expresses the ambiguity operator as the support function
of the difference set
$\myset{P}_X-\myset{P}_X
\coloneqq
\{\mu-\nu:\mu,\nu\in\myset{P}_X\}$,
a construction closely related to the difference body
in convex geometry (see, e.g. \cite{horvath2020convex}).
Hence, the ambiguity operator depends only on
the closed convex hull of this difference set.
This suggests a distinct perspective on distributional
uncertainty, allowing comparisons of degrees of uncertainty beyond
set inclusion (as illustrated in \ref{eg:M-Bern-amb}),
and revealing structural features through the behavior of ambiguity across test functions (as explored in \ref{sec:amb-spectrum}).
\end{rem}

\subsection{Ambiguity and probability metrics}
\label{subsec:stats-distance}

Recall the set $\myset{P}_{X}$ of probability measures representing
the distributional uncertainty of $X$. For any $\mu\in\myset{P}_{X}$,
write $\mu(\varphi)\coloneqq\int\varphi\diff\mu$ which is the expectation
of $\varphi(X)$ under distribution $\mu$. In this way, we can equivalently
write \ref{eq:amb-repr-abs} as
\begin{equation}
\amb[\varphi(X)]=\sup_{\mu,\nu\in\myset{P}_{X}}\abs{\mu(\varphi)-\nu(\varphi)}.\label{eq:amb-repr-abs-PX-1}
\end{equation}
We can see that it involves the discrepancy between $\mu$ and $\nu$
under a test function $\varphi$, so it naturally connects with various
kinds of discrepancy metrics between probability measures.

For instance, consider the first-order Wasserstein distance $W_1$.
For a random variable $X\in \myset{H}$,
due to the construction \ref{eq:H-L1} of $\myset{H}$, every $\mu\in\myset{P}_X$
has a finite first moment. Indeed, if $\mu=\lprob_\theta^X$ for some
$\theta\in\Theta$, then
\[
\int_{\R}\abs{x}\,\mu(\diff x)
=
\lexpt_\theta[\abs{X}]
<\infty.
\]
Thus $\myset{P}_X\subset\myset{P}_1(\R)$, the space of probability
measures on $\R$ with finite first moment, and $W_1(\mu,\nu)$ is finite for every $\mu,\nu\in\myset{P}_X$.

Recall that, for $\mu,\nu\in\myset{P}_1(\R)$,
\[
W_1(\mu,\nu)
\coloneqq
\inf_{\pi\in\Pi(\mu,\nu)}
\int_{\R^2}\abs{x-y}\,\pi(\diff x,\diff y),
\]
where $\Pi(\mu,\nu)$ denotes the set of couplings of $\mu$ and $\nu$.
By the Kantorovich--Rubinstein duality (\cite{villani2009optimal}),
\begin{equation}
W_1(\mu,\nu)
=
\sup_{\lip(\varphi)\leq 1}
\abs{\mu(\varphi)-\nu(\varphi)}, \label{eq:KR-duality}
\end{equation}
where $\lip(\varphi)$ denotes the Lipschitz constant of $\varphi$.
The diameter of $\myset{P}_X$ under metric $W_1$ is defined by
\[
\diam_{W_1}(\myset{P}_X)
\coloneqq
\sup_{\mu,\nu\in\myset{P}_X} W_1(\mu,\nu).
\]

\begin{prop}
\label{prop:amb-W1}
For every Lipschitz function $\varphi$,
\begin{equation}
\amb[\varphi(X)]\leq\lip(\varphi)\diam_{W_{1}}(\myset{P}_{X}).\label{eq:amb-up-bound}
\end{equation}
Moreover,
\begin{equation}
\diam_{W_{1}}(\myset{P}_{X})=\sup_{\lip(\varphi)\leq1}\amb[\varphi(X)].\label{eq:diam-sup-amb}
\end{equation}
\end{prop}

\begin{proof}
By the Kantorovich--Rubinstein duality \ref{eq:KR-duality},
\begin{align*}
\diam_{W_{1}}(\myset{P}_{X})
&=\sup_{\mu,\nu\in\myset{P}_{X}} W_{1}(\mu,\nu)\\
&=\sup_{\mu,\nu\in\myset{P}_{X}}
  \sup_{\lip(\varphi)\leq 1}
  \abs{\mu(\varphi)-\nu(\varphi)}\\
&=\sup_{\lip(\varphi)\leq 1}
  \sup_{\mu,\nu\in\myset{P}_{X}}
  \abs{\mu(\varphi)-\nu(\varphi)}\\
&=\sup_{\lip(\varphi)\leq 1}
  \amb[\varphi(X)],
\end{align*}
where the last equality follows from \ref{eq:amb-repr-abs-PX-1}.
This proves \ref{eq:diam-sup-amb}.

For \ref{eq:amb-up-bound}, let $L\coloneqq\lip(\varphi)$. If $L=0$,
then $\varphi$ is constant and $\amb[\varphi(X)]=0$. If $L>0$, then
$\lip(\varphi/L)=1$, so by \ref{eq:diam-sup-amb} and positive
homogeneity,
\[
\amb[\varphi(X)]
=
L\,\amb\left[\frac{\varphi(X)}{L}\right]
\leq
L\,\diam_{W_{1}}(\myset{P}_{X}).
\qedhere
\]
\end{proof}

\begin{rem}
\label{rem:amb-W1-width}
Recall that $\amb[\varphi(X)]$ can be interpreted as
the directional width of $\myset{P}_X$ along the test
function $\varphi$ (\ref{rem:amb-test-fn-support}).
By \ref{eq:amb-up-bound}, this width is bounded by
the product of the Lipschitz constant of $\varphi$
and the Wasserstein diameter of $\myset{P}_X$.
In fact, \ref{eq:diam-sup-amb} shows that
the supremum of these directional widths over
all $1$-Lipschitz test functions is precisely
the Wasserstein diameter.
\end{rem}

\ref{prop:amb-W1} illustrates a more general connection
between ambiguity and discrepancies between probability measures.
We briefly record two such observations.

\begin{rem}[Upper bounds via probability discrepancies]
\label{rem:amb-general-distance}
Suppose that a discrepancy $d$ between probability measures satisfies
\[
\abs{\mu(\varphi)-\nu(\varphi)}
\leq C_{\varphi}d(\mu,\nu),
\qquad \mu,\nu\in\myset{P}_{X},
\]
for some constant $C_{\varphi}$ depending on $\varphi$. Then
\[
\amb[\varphi(X)]
\leq
C_{\varphi}\diam_{d}(\myset{P}_{X}),
\qquad
\diam_{d}(\myset{P}_{X})
\coloneqq
\sup_{\mu,\nu\in\myset{P}_{X}}d(\mu,\nu).
\]
Thus, any such discrepancy provides an upper bound on ambiguity through
the corresponding diameter of the set of possible distributions.
\end{rem}

\begin{rem}[Ambiguity and integral probability metrics]
\label{rem:amb-IPM}
For a class $\fspgen$ of test functions, consider the
integral probability metric \citep{muller1997integral}
\[
d_{\fspgen}(\mu,\nu)
\coloneqq
\sup_{\varphi\in\fspgen}
\abs{\mu(\varphi)-\nu(\varphi)}.
\]
In general, $d_{\fspgen}$ is an extended pseudometric, which may take
infinite values. It becomes a metric when it is finite-valued and
$\fspgen$ is measure-determining.
By \ref{eq:amb-repr-abs-PX-1} and an interchange of suprema,
\[
\diam_{d_{\fspgen}}(\myset{P}_{X})
=
\sup_{\mu,\nu\in\myset{P}_{X}}
\sup_{\varphi\in\fspgen}
\abs{\mu(\varphi)-\nu(\varphi)}
=
\sup_{\varphi\in\fspgen}
\amb[\varphi(X)].
\]
Hence, the diameter of the distributional uncertainty set under an
integral probability metric is precisely the maximal ambiguity over
its associated class of test functions. In particular, taking
$\fspgen=\{\varphi\in\fsplip:\lip(\varphi)\leq 1\}$ recovers
\ref{eq:diam-sup-amb} by the Kantorovich--Rubinstein duality.
\end{rem}

\section{Ambiguity under test functions}
\label{sec:amb-test}

As in classical probability, the distribution of a random variable
under a sublinear expectation is described through expectations of
test functions (\ref{defn:G-distn}). Unlike the classical setting,
the resulting distributional functional is generally sublinear rather
than linear, reflecting uncertainty about the underlying distribution.

This motivates studying the ambiguity revealed by individual test
functions. In this section, we use the ambiguity operator to
characterize distributional certainty and investigate which test
functions may have zero ambiguity even when distributional
uncertainty is present.

\subsection{Distributional certainty}
\label{subsec:distn-certainty}

For a random variable $X$, its distribution under the sublinear expectation
is described by the functional
\[
\distn_X[\varphi]\coloneqq\expt[\varphi(X)],
\qquad \varphi\in\fspacedef(\R).
\]
Here $\fspacedef$ is the bounded Lipschitz class used in
\ref{defn:G-distn}, so $X\eqdistn Y$ means that
$\distn_X=\distn_Y$ on this class.

The functional $\distn_X$ is sublinear on $\fspacedef$.
When $\distn_X$ is linear, it means $X$ has distributional certainty.
The following definition is adapted from Definition~5 in \cite{hu2014independence}.

\begin{defn}[Distributional certainty]
\label{defn:distn-certainty}
A random variable $X$ has \emph{distributional certainty}
if $\distn_X$ is linear on $\fspacedef(\R)$. Otherwise, $X$ has
\emph{distributional uncertainty}.
\end{defn}

Similar to the construction of the ambiguity operator $\amb$ from
the sublinear expectation $\expt$, we define the ambiguity functional $\ambfn_X$ associated with $X$ by
\begin{equation}
\ambfn_X[\varphi]
\coloneqq \distn_X[\varphi]+\distn_X[-\varphi]
=\amb[\varphi(X)].
\label{eq:amb-distn-functional}
\end{equation}
We call $\ambfn_X[\varphi]$ the \emph{$\varphi$-ambiguity} of $X$.
While $\distn_X$ describes the sublinear distribution of $X$,
$\ambfn_X[\varphi]$ measures the ambiguity revealed by a particular
test function $\varphi$.

The ambiguity functional provides the following characterization
of distributional certainty in terms of test functions.

\begin{prop}
\label{prop:distn-certainty-amb}
A random variable $X$ has \emph{distributional certainty}
if and only if
\[
\ambfn_X[\varphi]=\amb[\varphi(X)]=0
\qquad\text{for all }\varphi\in\fspacedef.
\]
Equivalently, $X$ has \emph{distributional uncertainty}
if and only if there exists $\varphi\in\fspacedef$ such that
\[
\ambfn_X[\varphi]=\amb[\varphi(X)]>0.
\]
\end{prop}

\begin{proof}
Necessity follows from the linearity of $\distn_X$.
For sufficiency, if $\ambfn_X[\varphi]=0$ for all
$\varphi\in\fspacedef$, then
$\distn_X[-\varphi]=-\distn_X[\varphi]$.
By subadditivity,
\[
\distn_X[\varphi]-\distn_X[-\psi]
\leq \distn_X[\varphi+\psi]
\leq \distn_X[\varphi]+\distn_X[\psi].
\]
Since the two bounds coincide, $\distn_X$ is additive.
Together with the homogeneity from \ref{prop:expt-scaling},
this establishes its linearity.
The second assertion follows by negation.
\end{proof}

We next consider distributional certainty from the perspective of
the underlying probability measures. Under the representation
of $\expt$ by $\myset{P}$, the following characterization holds.

\begin{prop}[Probabilistic view of distributional certainty]
\label{prop:distn-certainty-prob}
A random variable $X$ has distributional certainty if and only if
$\myset{P}_X$ is a singleton.
\end{prop}

\begin{proof}
By \ref{prop:distn-certainty-amb} and the representation
\ref{eq:amb-repr-abs-PX-1}, $X$ has distributional certainty
if and only if
\[
\amb[\varphi(X)]=
\sup_{\mu,\nu\in\myset{P}_X}
|\mu(\varphi)-\nu(\varphi)|
=0
\qquad\text{for all }\varphi\in\fspacedef.
\]
This condition holds if $\myset{P}_X$ is a singleton. Conversely, if the condition holds, then any
$\mu,\nu\in\myset{P}_X$ satisfy
\[
\mu(\varphi)=\nu(\varphi)
\qquad\text{for all }\varphi\in\fspacedef.
\]
Since bounded Lipschitz functions determine Borel probability
measures on $\R$, it follows that $\mu=\nu$.
Hence $\myset{P}_X$ is a singleton.
\end{proof}

\begin{rem}
\ref{prop:distn-certainty-prob}
also admits a geometric interpretation.
By \ref{eq:diam-sup-amb}, zero $\varphi$-ambiguity
for all Lipschitz functions with $\operatorname{Lip}(\varphi)\leq 1$
is equivalent to
\[
\diam_{W_1}(\myset{P}_X)=0,
\]
which holds if and only if $\myset{P}_X$ is a singleton.
Thus, distributional certainty is also characterized by
the vanishing Wasserstein diameter of $\myset{P}_X$.
\end{rem}

When $\myset{P}_X$ is a singleton, the distribution of $X$
is uniquely determined, as in classical probability.
We formalize this situation with the following terminology.

\begin{defn}[Classical distribution]
\label{defn:class-distn}
A random variable $X$ follows a \emph{classical distribution}
if $\myset{P}_X$ is a singleton.
\end{defn}

\begin{rem}
If $X$ follows a classical distribution, all probability measures
in $\myset{P}$ induce the same distribution of $X$. Consequently,
for any $\lprob_0\in\myset{P}$,
\[
\expt[\varphi(X)]
=
\sup_{\lprob\in\myset{P}}
\lexpt_{\lprob}[\varphi(X)]
=
\lexpt_{\lprob_0}[\varphi(X)]
\]
for every $\varphi\in\fspacedef$.
Thus, $\expt$ agrees with a linear expectation on random variables
of the form $\varphi(X)$, even though $\expt$ itself need not be
linear on its entire domain.
\end{rem}

This highlights an important distinction between uncertainty in
the underlying probability measures, represented by $\myset{P}$,
and uncertainty in the distribution of a particular random
variable, represented by $\myset{P}_X$.
In particular, $\myset{P}_X$ may be a singleton even when
$\myset{P}$ is not.
A trivial example is a constant random variable, which has the
same distribution under every probability measure.
The following example illustrates this distinction in a
nontrivial setting.

\begin{eg}[A classical distribution under a non-singleton $\myset{P}$]
\label{eg:classical-distn-nonsingle-P}
Let $\Omega=\{a,b,c,d\}$ and $\sgf{F}=2^\Omega$.
Let $X(\omega)=0$ for $\omega\in\{a,b\}$ and
$X(\omega)=1$ for $\omega\in\{c,d\}$.
Let $\myset{P}=\{\lprob_1,\lprob_2\}$, where
$\lprob_1$ and $\lprob_2$ assign probability masses
\[
(1/3,0,2/3,0)
\quad\text{and}\quad
(0,1/3,0,2/3),
\]
respectively, to the elements $(a,b,c,d)$.
Then, for $i=1,2$,
\begin{align*}
\lprob_i(X=0)&=\lprob_i(\{a,b\})=1/3,\\
\lprob_i(X=1)&=\lprob_i(\{c,d\})=2/3.
\end{align*}
Thus, $\lprob_1^X=\lprob_2^X$, so $\myset{P}_X$
is a singleton even though $\myset{P}$ is not.
Hence, $X$ follows a classical distribution.
\end{eg}

We can construct more involved examples by using product
spaces. On a measurable space $(\Omega,\sgf{F})$,
two probability measures $\lprob_{1}$ and $\lprob_{2}$ may agree
on $\sigma(X)$ %
but disagree
on the larger $\sigma$-field $\sgf{F}$.

The preceding results, \ref{prop:distn-certainty-amb,prop:distn-certainty-prob}, yield the following characterizations of distributional certainty.

\begin{thm}[Characterizations of distributional certainty]
\label{thm:distn-certainty}
Let $\myset{P}$ be a nonempty family of probability measures
on $(\Omega,\sigmafield{F})$ and $X$ is a random variable.
The following are equivalent:
\begin{enumerate}
\item $X$ has distributional certainty, that is, $\distn_X$
      is linear on $\fspacedef(\R)$.
\item $\amb[\varphi(X)]=0$ for every
      $\varphi\in\fspacedef(\R)$.
\item $X$ follows a classical distribution, that is,
      $\myset{P}_X$ is a singleton.
\end{enumerate}
\end{thm}

\begin{rem}
In \ref{thm:distn-certainty}, the space
$\fspacedef(\R)$ in (i) and (ii) can be replaced by
$\fspCb(\R)$.
Indeed, either condition on $\fspacedef(\R)$ implies that
$\myset{P}_X$ is a singleton, which in turn implies both
conditions on $\fspCb(\R)$.
The converse follows from
$\fspacedef(\R)\subseteq\fspCb(\R)$.
\end{rem}

To conclude this subsection, we introduce the notions of
identical ambiguity, ambiguity comparison, and convergence
in ambiguity, paralleling the corresponding distributional
notions under $\expt$ (\ref{defn:G-distn}).

\begin{defn}
\label{defn:amb-related-notions}
Under a sublinear expectation $\expt$, we define
the following notions for $\R^d$-valued random vectors.
\begin{enumerate}
    \item Random vectors $X$ and $Y$ have
    \emph{identical ambiguity}, denoted by
    $X\eqamb Y$, if
    \[
    \amb[\varphi(X)]=\amb[\varphi(Y)],
    \qquad \text{for all }\varphi\in\fspacedef.
    \]

    \item The ambiguity of $X$ is
    \emph{no greater than} that of $Y$,
    denoted by $X\leamb Y$, if
    \[
    \amb[\varphi(X)]\leq\amb[\varphi(Y)],
    \qquad \text{for all }\varphi\in\fspacedef.
    \]

    \item A sequence $\{X_n\}_{n=1}^\infty$
    \emph{converges in ambiguity} to $X$,
    denoted by $X_n\convergeto{\text{amb}}X$, if
    \[
    \lim_{n\to\infty}\amb[\varphi(X_n)]
    =\amb[\varphi(X)],
    \qquad \text{for all }\varphi\in\fspacedef.
    \]
\end{enumerate}
\end{defn}

By \ref{defn:G-distn}, $X\ledist Y$ implies $X\leamb Y$,
but the converse does not hold.
Thus, ambiguity comparison provides a more general way
to compare the degree of distributional uncertainty.
In particular, $X\eqdistn Y$ implies $X\eqamb Y$,
but the converse fails: random variables with different
classical distributions have identical (zero) ambiguity.
The following example illustrates these distinctions under distributional uncertainty.

\begin{eg}
\label{eg:M-Bern-amb}
Let $X$ and $Y$ follow $\M$-Bernoulli distributions
(\ref{eg:M-Bern}) with parameter intervals
$\intvlfp{p}$ and $\intvlfp{q}$, respectively.
A representing uncertainty set for $X$ is
\[
\myset{P}_X
=\bigl\{\distname{Bern}(\lambda):
        \lambda\in\intvlfp{p}\bigr\},
\]
and similarly for $Y$.
For any $\varphi\in\fspacedef$, writing
$d_\varphi=\varphi(1)-\varphi(0)$ gives
\[
\expt[\varphi(X)]
=\sup_{\lambda\in\intvlfp{p}}
\bigl(\varphi(0)+\lambda d_\varphi\bigr)
=\varphi(0)+\myupper{p}\,d_\varphi^+
-\mylower{p}\,d_\varphi^-,
\]
where $d_\varphi^+$ and $d_\varphi^-$ denote the
positive and negative parts of $d_\varphi$, respectively.
Hence,
\[
\amb[\varphi(X)]
=|d_\varphi|(\myupper{p}-\mylower{p}).
\]
Consequently, $X\eqdistn Y$ if and only if
$\intvlfp{p}=\intvlfp{q}$, whereas
\[
X\eqamb Y
\iff
\myupper{p}-\mylower{p}
=\myupper{q}-\mylower{q}.
\]
Thus, distinct parameter intervals of the same length
yield different distributions with identical ambiguity.
Similarly, $X\ledist Y$ if and only if
$\intvlfp{p}\subseteq\intvlfp{q}$, whereas
\[
X\leamb Y
\iff
\myupper{p}-\mylower{p}
\leq\myupper{q}-\mylower{q}.
\]
For instance, if $\intvlfp{p}=[0.49,0.51]$
and $\intvlfp{q}=[0.3,0.5]$, the former exhibits
less uncertainty about the Bernoulli parameter than
the latter. Since the intervals are not nested, neither
$X\ledist Y$ nor $Y\ledist X$ holds,
whereas $X\leamb Y$.
This illustrates how ambiguity comparison provides
a more general way to compare the degree of
distributional uncertainty, even when the underlying
uncertainty sets are not nested.
\end{eg}

This $\M$-Bernoulli example also shows that the ambiguity functional
reflects certain features of the representing uncertainty set,
in this case, the length of the parameter interval.
In general, it can also depend on other features, including
the location of the uncertainty set, as illustrated later
in \ref{eg:dirac-spectrum}.

\begin{prop}
\label{prop:amb-converge}
Convergence in distribution implies convergence in ambiguity.
That is, if $X_n\convergeto{\dist}X$, then
$X_n\convergeto{\text{amb}}X$.
\end{prop}

\begin{proof}
For every $\varphi\in\fspacedef$, convergence in distribution (\ref{defn:G-distn})
implies
\[
\distn_{X_n}[\varphi]\to\distn_X[\varphi],
\qquad
\distn_{X_n}[-\varphi]\to\distn_X[-\varphi].
\]
Adding these limits and using \cref{eq:amb-distn-functional}
gives the result.
\end{proof}

\begin{rem}
The converse does not hold in general. For example, a sequence
of random variables with classical distributions has zero
ambiguity throughout, even if their distributions do not necessarily
converge.
\end{rem}

\subsection{Ambiguity null space and level sets}
\label{subsec:amb-null-space}

While \ref{thm:distn-certainty} characterizes distributional
certainty through zero $\varphi$-ambiguity for every test function
$\varphi$, a distributionally uncertain random variable may still
have zero $\varphi$-ambiguity for particular test functions.
This motivates the following definition.

\begin{defn}[Ambiguity null space]
\label{defn:amb-null-space}
For a random variable $X$, define
\[
\mathcal{A}_0(X)
:=
\left\{
\varphi\in\fspacedef(\R):
\amb[\varphi(X)]=0
\right\},
\]
called the \emph{ambiguity null space} of $X$.
It consists of all test functions under which the transformed
random variable $\varphi(X)$ has zero ambiguity.
\end{defn}

\begin{rem}
Since constant functions have zero ambiguity,
$\myset{A}_0(X)$ is always non-empty.
Moreover, by \ref{thm:distn-certainty}, $X$ has
distributional certainty if and only if
$\myset{A}_0(X)=\fspacedef$.
\end{rem}

\begin{rem}%
The ambiguity null space can be defined more generally
for a random vector $X:\Omega\to\R^d$
and a linear space of test functions $\fspgen(\R^d)$,
provided that $\varphi(X)\in\myset{H}$ for every
$\varphi\in\fspgen(\R^d)$.
In this setting, define
\[
\ambspnull(X;\fspgen)
:=
\left\{
\varphi\in\fspgen(\R^d):
\amb[\varphi(X)]=0
\right\}.
\]
The preceding definition corresponds to the case
$d=1$ and $\fspgen=\fspacedef$. Other choices of test-function spaces are discussed in \ref{subsec:expt-space};
see also \cite{peng2019nonlinear} (Section 1.1).
\end{rem}

Although the underlying expectation is sublinear,
the ambiguity null space has a \emph{linear} structure,
as shown by the following result.

\begin{prop}
\label{prop:amb-null-linear-space}
The ambiguity null space $\myset{A}_0(X)$ is a
linear subspace of $\fspacedef(\R)$.
\end{prop}

\begin{proof}
For any $f,g\in\myset{A}_0(X)$ and $a,b\in\R$,
the absolute homogeneity and subadditivity of
the ambiguity operator give
\[
0\le \amb[(af+bg)(X)]
\le |a|\amb[f(X)]+|b|\amb[g(X)]
=0.
\]
Hence $af+bg\in\myset{A}_0(X)$,
which proves the result.
\end{proof}

The linearity of the ambiguity null space can also
be understood through the seminorm structure of
the ambiguity operator.
Recall the ambiguity functional $\ambfn_X$ defined in
\ref{eq:amb-distn-functional} by
$\ambfn_X[\varphi]:=\amb[\varphi(X)]$.
Since $\amb$ is a seminorm on $\myset{H}$
(see \ref{rem:amb-as-seminorm}),
the functional $\ambfn_X$ is also a seminorm
on $\fspacedef(\R)$. Indeed, it satisfies:
\begin{itemize}
\item \emph{Subadditivity:}
For any $\varphi,\psi\in\fspacedef(\R)$,
$\ambfn_X[\varphi+\psi]
\leq \ambfn_X[\varphi]+\ambfn_X[\psi]$.
\item \emph{Absolute homogeneity:}
For any $\lambda\in\R$ and
$\varphi\in\fspacedef(\R)$,
$\ambfn_X[\lambda\varphi]
=|\lambda|\ambfn_X[\varphi]$.
\end{itemize}
Consequently, the ambiguity null space is precisely
the kernel of this seminorm:
\[\myset{A}_0(X)=\ker\ambfn_X.\]
Thus, the linearity established in
\ref{prop:amb-null-linear-space}
also follows from the general fact that
the kernel of a seminorm is a linear subspace.

\begin{rem}
\label{rem:linear-functional-amb-null}
The distributional functional $\distn_X$, although sublinear in general,
is linear when restricted to the ambiguity null space $\ambspnull(X)$.
Indeed, $\ambfn_X[\varphi]=0$ for every
$\varphi\in\ambspnull(X)$, and the argument follows
as in the proof of \ref{prop:distn-certainty-amb}.
\end{rem}

The following result shows that \emph{greater} ambiguity across all test functions implies a \emph{smaller} ambiguity null space.

\begin{prop}
\label{prop:amb-null-space-comp}
If $X\leamb Y$, then
\[
\myset{A}_0(Y)\subseteq\myset{A}_0(X).
\]
In particular, if $X\eqamb Y$, then
$\myset{A}_0(X)=\myset{A}_0(Y)$.
\end{prop}

\begin{proof}
If $\varphi\in\myset{A}_0(Y)$, then
$0\leq\amb[\varphi(X)]\leq\amb[\varphi(Y)]=0$.
Hence $\varphi\in\myset{A}_0(X)$.
The equality follows by symmetry.
\end{proof}

The following example illustrates the ambiguity null space using Dirac measures.

\begin{eg}
\label{eg:dirac-null-space}
Let $\delta_s$ denote the Dirac measure at $s\in\R$.
Suppose $\myset{P}_X=\{\delta_s:s\in S\}$,
where $S\subset\R$ is nonempty. When $S=[a,b]$, this uncertainty set
represents the maximal distribution $\Maximal[a,b]$
(\ref{defn:maximal}).
Then
$
\ambfn_X[\varphi]
=\sup_{s\in S}\varphi(s)-\inf_{s\in S}\varphi(s),
$
so
\[
\ambspnull(X)
=\{\varphi\in\fspacedef:
\varphi\text{ is constant on }S\}.
\]
If $\myset{P}_Y=\{\delta_s:s\in S'\}$ with
$S\subseteq S'$, then
$\ambfn_X[\varphi]\leq\ambfn_Y[\varphi]$
for every $\varphi\in\fspacedef$, implying
$\ambspnull(Y)\subseteq\ambspnull(X)$,
as in \ref{prop:amb-null-space-comp}.
Intuitively, a larger $S$ requires test functions
to be constant on a larger set, resulting in a
smaller null space.
\end{eg}

In general, we can classify test functions according to the
ambiguity width they reveal about $X$.
For each $\alpha\geq0$, define
\[
\myset{A}_{\alpha}(X)
\coloneqq
\{\varphi\in\fspacedef(\R):
\amb[\varphi(X)]=\alpha\}.
\]
We call $\myset{A}_{\alpha}(X)$ the
\emph{ambiguity level set} of $\ambfn_X$ at level $\alpha$.
In particular, $\myset{A}_0(X)$ is the ambiguity null space.

Since $\amb[\varphi(X)]\geq0$ for every test function,
these level sets form a partition of the test-function space:
\[
\fspacedef(\R)
=\bigcup_{\alpha\geq0}\myset{A}_{\alpha}(X).
\]
Unlike the zero level set, any nonempty positive level set
$\myset{A}_{\alpha}(X)$, $\alpha>0$,
is not a linear subspace, as it does not contain
the zero function.

As long as $X$ has distributional uncertainty,
\emph{every} positive ambiguity level is \emph{attainable},
regardless of how small the underlying uncertainty may be. This follows from the absolute homogeneity of the ambiguity operator.

\begin{prop}
\label{prop:varphi-alpha}
If $X$ has distributional uncertainty, then
$\myset{A}_{\alpha}(X)\neq\emptyset$
for every $\alpha>0$.
\end{prop}

\begin{proof}
Since $X$ has distributional uncertainty,
there exists $\varphi_*\in\fspacedef(\R)$ such that
$\alpha_*:=\amb[\varphi_*(X)]>0$.
For any $\alpha>0$, let
$\varphi_\alpha:=(\alpha/\alpha_*)\varphi_*$.
By absolute homogeneity,
\[
\amb[\varphi_\alpha(X)]
=\frac{\alpha}{\alpha_*}\amb[\varphi_*(X)]
=\alpha.
\]
Hence $\varphi_\alpha\in\myset{A}_\alpha(X)$,
as required.
\end{proof}

The special role of the ambiguity null space (with $\alpha = 0$) is that its elements can be added to any test function without changing its ambiguity.

\begin{prop}[Invariance under null-space additions]
\label{prop:amb-null-invariance}
For any $\alpha\geq 0$, if
$f\in\myset{A}_{\alpha}(X)$ and
$g\in\myset{A}_0(X)$, then
$f+g\in\myset{A}_{\alpha}(X)$.
Equivalently,
\[
\myset{A}_{\alpha}(X)+\myset{A}_0(X)
=\myset{A}_{\alpha}(X),
\]
where $A+B:=\{f+g:f\in A,\ g\in B\}$
denotes the sum of two sets of functions.
\end{prop}

\begin{proof}
By \ref{prop:amb-sum-2}, since
$\amb[g(X)]=0$, we have
\[
\amb[(f+g)(X)]
=\amb[f(X)]
=\alpha.
\]
Hence $f+g\in\myset{A}_{\alpha}(X)$,
which establishes
$\myset{A}_{\alpha}(X)+\myset{A}_0(X)
\subseteq\myset{A}_{\alpha}(X)$.
The reverse inclusion follows from
$0\in\myset{A}_0(X)$.
\end{proof}

The ambiguity null space also induces a natural
equivalence relation on the test-function space.
For $f,g\in\fspacedef(\R)$, define
\[
f\sim g
\quad\Longleftrightarrow\quad
f-g\in\myset{A}_0(X).
\]
Since $\myset{A}_0(X)$ is a linear subspace,
$\sim$ is an equivalence relation.
The equivalence class of $f$ is given by
\[
[f]
:=
\{g\in\fspacedef(\R):g\sim f\}
=f+\myset{A}_0(X).
\]

By \ref{prop:amb-null-invariance},
equivalent test functions have the same degree
of ambiguity:
\[
f\sim g
\quad\Longrightarrow\quad
\amb[f(X)]=\amb[g(X)].
\]
More precisely, $f\sim g$ means that
the expectation of $f(X)-g(X)$ is the same
under every probability measure in the
representing family $\myset{P}$, although this common
expectation need not be zero.

The collection of equivalence classes forms
the \emph{quotient space}
$\fspacedef(\R)/\myset{A}_0(X)$,
with the usual operations
$[f]+[g]=[f+g]$ and $a[f]=[af]$.
Moreover, the functional
\[
\ambxnorm{[f]}:=\ambfn_X[f]
\]
is well-defined by
\ref{prop:amb-null-invariance}.
It defines a norm on the quotient space,
since subadditivity and absolute homogeneity
are inherited from $\ambfn_X$, while
$\ambxnorm{[f]}=0$ if and only if $[f]=[0]$.
Thus, the quotient space identifies test functions
whose differences have zero ambiguity,
while retaining their degrees of ambiguity
through the induced norm.

\begin{rem}[Equivalence classes and ambiguity levels]
Each ambiguity level set is a union of equivalence classes,
but test functions with the same ambiguity need not be equivalent.
Indeed, if $\ambfn_X[f]>0$, then $f$ and $-f$ have the same
ambiguity, whereas
\[
\ambfn_X[f-(-f)]=2\ambfn_X[f]>0.
\]
Thus, $[f]\neq[-f]$.
In terms of the quotient space, each positive ambiguity level
corresponds to the collection of equivalence classes
with the same induced norm.
\end{rem}

\begin{rem}[Completion of the quotient space]
Let $\myset{V}=\fspacedef(\R)$.
The normed quotient space
$\myset{V}/\myset{A}_0(X)$
admits a completion under the induced norm
$\ambxnorm{\cdot}$, denoted by $\widehat{\myset{V}}_X$.
This completion is a Banach space, with the
quotient space embedded as a dense subspace.
\end{rem}

Finally, we conclude this subsection with two consequences of the ambiguity
operator that illustrate how its basic properties simplify the
construction of test functions with prescribed expectation uncertainty
and streamline the corresponding proofs.

We first strengthen \ref{prop:varphi-alpha} by requiring
the test function to be nonnegative.

\begin{prop}
\label{prop:varphi-alpha-pos}
If $X$ has distributional uncertainty, then for every $\alpha>0$,
there exists a nonnegative $\varphi_\alpha^*\in\fspacedef(\R)$
such that $\amb[\varphi_\alpha^*(X)]=\alpha$.
\end{prop}

\begin{proof}
By \ref{prop:varphi-alpha}, there exists
$\varphi_\alpha\in\fspacedef(\R)$ such that
$\amb[\varphi_\alpha(X)]=\alpha$.
Since $\varphi_\alpha$ is bounded, let
$L:=\inf_{x\in\R}\varphi_\alpha(x)$
and set $\varphi_\alpha^*:=\varphi_\alpha-L$.
Then $\varphi_\alpha^*\in\fspacedef(\R)$ is nonnegative,
and translation invariance gives
\[
\amb[\varphi_\alpha^*(X)]
=\amb[\varphi_\alpha(X)-L]
=\amb[\varphi_\alpha(X)]
=\alpha.\qedhere
\]
\end{proof}

More generally, scaling and translation allow us to realize
any prescribed interval of expectations.

\begin{cor}
\label{cor:varphi-ab-pos}
If $X$ has distributional uncertainty, then for any
interval $I=[a,b]\subset\R$, there exists
$\varphi_I\in\fspacedef(\R)$ such that
\begin{equation*}
\bigl[-\expt[-\varphi_I(X)],\expt[\varphi_I(X)]\bigr]
=[a,b].
\end{equation*}
\end{cor}

\begin{proof}
If $a=b$, take $\varphi_I\equiv a$.
Suppose $a<b$ and let $\alpha:=b-a>0$.
By \ref{prop:varphi-alpha}, choose
$\varphi_\alpha\in\fspacedef(\R)$ such that
$\amb[\varphi_\alpha(X)]=\alpha$.
Set $\delta:=b-\expt[\varphi_\alpha(X)]$
and $\varphi_I:=\varphi_\alpha+\delta$.
By translation invariance,
$\amb[\varphi_I(X)]=\alpha$. Meanwhile, $\expt[\varphi_I(X)]=\expt[\varphi_\alpha(X)]+\delta = b$.
Consequently,
\[
-\expt[-\varphi_I(X)]
=\expt[\varphi_I(X)]-\amb[\varphi_I(X)]
=b-\alpha=a.\qedhere
\]
\end{proof}

\begin{rem}
The conclusion of \ref{cor:varphi-ab-pos} relies on
allowing arbitrary positive scaling of test functions
(\ref{prop:varphi-alpha}).
For $X\in\myset{H}$, if we impose the constraint
$\lip(\varphi)\leq 1$, the supremum of the attainable
interval widths is the Wasserstein diameter
$\diam_{W_1}(\myset{P}_X)$ by \ref{rem:amb-W1-width}.
\end{rem}

\begin{rem}
\ref{cor:varphi-ab-pos} is related to
\cite[Lemma~16]{hu2014independence}, which considers
nonnegative test functions and a more restricted form
of expectation uncertainty.
The ambiguity operator provides a direct construction
of arbitrary expectation intervals through scaling
and translation.
\end{rem}

\subsection{Stability under limits}
\label{subsec:amb-stability}

Since the ambiguity null space is a linear subspace, it is closed
under finite linear combinations. This naturally raises the
question of whether it is also stable under limits, and more
generally, whether the same holds for ambiguity level sets.
We establish some basic stability results under different notions
of convergence.

First, the seminorm properties of $\ambfn_X$ yield
a basic closure property of the ambiguity null space.

\begin{rem}
\label{rem:amb-null-close-Ax}
The ambiguity null space $\ambspnull(X)$ is closed under
convergence induced by the seminorm $\ambfn_X$.
Indeed, if $\varphi_n\in\ambspnull(X)$,
$\varphi\in\fspacedef$, and
$\ambfn_X[\varphi_n-\varphi]\to0$, then
\[
0\leq\ambfn_X[\varphi]
\leq\ambfn_X[\varphi-\varphi_n]
+\ambfn_X[\varphi_n]
=\ambfn_X[\varphi-\varphi_n]\longrightarrow0.
\]
Hence $\varphi\in\ambspnull(X)$.
\end{rem}

We next consider pointwise convergence. Although the dominated
convergence theorem does not generally hold under sublinear
expectations, the ambiguity null space remains stable under
dominated pointwise convergence. The key observation is that
zero ambiguity ensures the coincidence of expectations under
all representing probability measures, allowing the classical
dominated convergence theorem to be applied under each measure. (This argument does not generally extend to functions outside the ambiguity null space.)

\begin{thm}[Stability under dominated convergence]
\label{prop:amb-null-dominated}
Let $\varphi_n\in\ambspnull(X)$ and
$\varphi\in\fspacedef$.
Suppose $\varphi_n(x)\to\varphi(x)$ for every $x$, and
there exists a nonnegative measurable function $g$ such that
\[
\abs{\varphi_n(x)}\leq g(x)
\quad\text{for all }n,x,
\qquad
\lexpt_{\lprob}[g(X)]<\infty
\quad\text{for every }\lprob\in\myset{P}.
\]
Then $\varphi\in\ambspnull(X)$.
\end{thm}

\begin{proof}
Since $\ambfn_X[\varphi_n]=0$, for each $n$ there exists
$c_n\in\R$ such that
\[
\lexpt_{\lprob}[\varphi_n(X)]=c_n
\quad\text{for every }\lprob\in\myset{P}.
\]
By the classical dominated convergence theorem, for every
$\lprob\in\myset{P}$,
\[
\lexpt_{\lprob}[\varphi(X)]
=\lim_{n\to\infty}\lexpt_{\lprob}[\varphi_n(X)]
=\lim_{n\to\infty}c_n.
\]
In particular, the limit on the right exists and is independent
of $\lprob$. Hence $\ambfn_X[\varphi]=0$.
\end{proof}

\begin{rem}
\label{rem:amb-null-stability-gen}
The theorem includes uniformly bounded pointwise convergence
as a special case. It also applies to monotone pointwise
convergence, since
$\abs{\varphi_n}\leq\abs{\varphi_1}+\abs{\varphi}$.

More generally, the proof only requires convergence of
expectations under each representing probability measure:
\begin{equation*}
\lexpt_{\lprob}[\varphi_n(X)]
\longrightarrow
\lexpt_{\lprob}[\varphi(X)]
\quad\text{for every }\lprob\in\myset{P}.
\end{equation*}
This observation also provides a basis for studying the
stability of the ambiguity null space in other test-function
spaces, including those containing unbounded functions,
under suitable integrability conditions.
\end{rem}

\begin{rem}
\label{rem:amb-null-test-fn}
The preceding stability result suggests using suitable
families of test functions to investigate distributional
uncertainty. For example, suppose
$\{\phi_k\}_{k\geq1}\subset\ambspnull(X)$ and consider
$
\varphi_n(x)=\sum_{k=1}^{n}a_k\phi_k(x).
$
By linearity of the space, $\varphi_n\in\ambspnull(X)$ for every $n$.
If the series converges pointwise to
\[
\varphi(x)=\sum_{k=1}^{\infty}a_k\phi_k(x),
\]
where $\varphi\in\fspacedef$, and the partial sums satisfy
the domination condition of \ref{prop:amb-null-dominated},
then $\varphi\in\ambspnull(X)$.
Thus, the null-space property extends from a family of
test functions to their admissible infinite linear
combinations.
This indicates studying distributional uncertainty through
\emph{structured} families of test functions,
a perspective that also motivates the study in
\ref{sec:amb-spectrum}.
\end{rem}

We now turn to general ambiguity level sets
$\ambsp_\alpha(X)$, where $\alpha\geq0$.
Unlike \ref{prop:amb-null-dominated} for ambiguity null space, dominated
convergence alone does not ensure stability of these
level sets, since limits need not commute with
suprema over $\myset{P}$.
We therefore consider other forms of convergence
that allow us to control ambiguity under limits.
The following continuity estimate provides a useful
starting point.

For $X,Y\in\myset{H}$, subadditivity and monotonicity give
\[
\expt[X]-\expt[Y]
\leq\expt[X-Y]
\leq\expt[\abs{X-Y}].
\]
Interchanging $X,Y$ and applying the same argument to
$-X,-Y$, we obtain
\begin{equation}
\label{eq:amb-level-continuity}
\abs{\amb[X]-\amb[Y]}
\leq 2\expt[\abs{X-Y}].
\end{equation}
Thus, the ambiguity operator is continuous under convergence
in the $L^1$-seminorm
$\expt[\abs{\cdot}]$.

We first consider uniform convergence. Write
$\norm{\varphi}_\infty
\coloneqq\sup_{x\in\R}\abs{\varphi(x)}$.

\begin{prop}[Stability under uniform convergence]
\label{prop:stable-amb-level-uniform}
Let $\alpha\geq0$ and
$\{\varphi_n\}_{n\geq1}\subset\ambsp_\alpha(X)$.
If $\varphi\in\fspacedef$ and
$
\norm{\varphi_n-\varphi}_\infty\longrightarrow0,
$
then $\varphi\in\ambsp_\alpha(X)$.
\end{prop}

\begin{proof}
By \ref{eq:amb-level-continuity},
\[
\begin{aligned}
\abs{\ambfn_X[\varphi_n]-\ambfn_X[\varphi]}
&\leq
2\expt[\abs{\varphi_n(X)-\varphi(X)}]\\
&\leq
2\norm{\varphi_n-\varphi}_\infty
\longrightarrow0.
\end{aligned}
\]
Since $\ambfn_X[\varphi_n]=\alpha$ for every $n$,
we conclude that $\ambfn_X[\varphi]=\alpha$.
\end{proof}

\begin{rem}
\ref{prop:stable-amb-level-uniform} remains valid for
unbounded test functions, provided
$\varphi_n(X)$ and $\varphi(X)$ belong to $\myset{H}$.
\end{rem}

We next consider monotone pointwise convergence, which
need not be uniform on $\R$. Nevertheless, for bounded
Lipschitz test functions, monotonicity and the integrability
of $X$ ensure convergence in the upper $L^1$-seminorm.
Here, $\expt[\abs{X}]<\infty$ follows from
\ref{eq:H-L1}.

We first establish an auxiliary result.

\begin{lem}
\label{lem:upper-cont-varphi}
Let $X\in\myset{H}$ and
$\{\psi_n\}_{n\geq1}\subset\fspacedef$.
If $\psi_n\downarrow0$ pointwise, then
\[
\expt[\psi_n(X)]\downarrow0.
\]
\end{lem}

\begin{proof}
For $R>0$, let
$k_{n,R}
\coloneqq \max_{\abs{x}\leq R}\psi_n(x)$ and
$M\coloneqq \norm{\psi_1}_\infty$.
Since $\psi_n$ are continuous and decrease pointwise to
zero, Dini's theorem on $[-R,R]$ gives
$k_{n,R}\downarrow0$. Moreover,
\[
0\leq\psi_n(x)
\leq k_{n,R}+M\ind{\abs{x}>R}
\leq k_{n,R}+\frac{M}{R}\abs{x}.
\]
By monotonicity and sublinearity,
\[
0\leq\expt[\psi_n(X)]
\leq k_{n,R}+\frac{M}{R}\expt[\abs{X}].
\]
Since $k_{n,R}\downarrow0$, letting $n\to\infty$ gives
$\lim_{n\to\infty}\expt[\psi_n(X)]
\leq\frac{M}{R}\expt[\abs{X}].
$
As $R>0$ is arbitrary and
$\expt[\abs{X}]<\infty$ by \ref{eq:H-L1},
we conclude that $\expt[\psi_n(X)]\downarrow0$.
\end{proof}

\begin{prop}[Stability under monotone limits]
\label{prop:stable-amb-level-set}
Let $\alpha\geq0$ and
$\{\varphi_n\}_{n\geq1}\subset\ambsp_\alpha(X)$.
Suppose $\varphi\in\fspacedef$ and either
\[
\varphi_n\uparrow\varphi
\qquad\text{or}\qquad
\varphi_n\downarrow\varphi
\]
pointwise. Then $\varphi\in\ambsp_\alpha(X)$.
\end{prop}

\begin{proof}
Under either monotone convergence direction,
$\abs{\varphi_n-\varphi}\in\fspacedef$
decreases pointwise to zero.
By \ref{lem:upper-cont-varphi},
\[
\expt[\abs{\varphi_n(X)-\varphi(X)}]
\longrightarrow0.
\]
Consequently, \ref{eq:amb-level-continuity} yields
\[
\abs{\ambfn_X[\varphi_n]-\ambfn_X[\varphi]}
\leq
2\expt[\abs{\varphi_n(X)-\varphi(X)}]
\longrightarrow0.
\]
Since $\ambfn_X[\varphi_n]=\alpha$ for every $n$,
it follows that $\ambfn_X[\varphi]=\alpha$.
\end{proof}

\begin{rem}
The stability result in \ref{prop:stable-amb-level-set}
can also be extended to broader test-function spaces,
such as $\fspace$, under suitable conditions.
A corresponding monotone-continuity result for $\fspace$
is given in \cite[Lemma~1.3.4]{peng2019nonlinear}.
\end{rem}

\section{Ambiguity spectrum}
\label{sec:amb-spectrum}

As illustrated in \ref{eg:classical-distn-nonsingle-P},
the distributional uncertainty set $\myset{P}_X$
may be a singleton even when the underlying set
$\myset{P}$ is not.
This motivates investigating distributional certainty
for individual random variables. Recall that $X$ has distributional certainty if and
only if $\ambspnull(X)=\fspacedef$, or equivalently,
\[
\amb[\varphi(X)]=0
\qquad\text{for all }\varphi\in\fspacedef.
\]
In practice, examining the entire function space
is infeasible. Motivated by the preceding discussion
of structured test functions in
\ref{rem:amb-null-test-fn}, we ask whether a smaller,
structured family suffices to determine distributional
certainty. \ref{thm:amb-cos-sin} provides an
affirmative answer using Fourier test functions.

\subsection{Fourier criterion and ambiguity spectrum}

\begin{thm}[Fourier criterion]
\label{thm:amb-cos-sin}
Under a sublinear expectation $\expt$, a random
variable $X$ has distributional certainty if and only if
\begin{equation}
\amb[\cos(tX)]=\amb[\sin(tX)]=0\quad\text{for any }t\in\R.\label{eq:amb-cos-sin-0}
\end{equation}
In other words, $X$ has distributional uncertainty if and only if
there exists $t\in\R$ such that
\[
\amb[\cos(tX)]>0\text{ or }\amb[\sin(tX)]>0.
\]
\end{thm}

\begin{rem}
The Fourier criterion requires no additional moment or
tail conditions on $X$.
Despite the sublinearity of $\expt$, the linearity
and stability of the ambiguity null space
(\ref{prop:amb-null-dominated}) motivate the use
of structured families of test functions,
as discussed in \ref{rem:amb-null-test-fn}.
For the Fourier family, a direct characterization
follows from the uniqueness of characteristic
functions, without requiring an approximation argument.
\end{rem}

\begin{proof}
It suffices to show that if \ref{eq:amb-cos-sin-0} holds then $X$ has distributional
certainty, since the converse is immediate. In fact, given \ref{eq:amb-cos-sin-0},
for any two probability laws $\lprob^{X}_{1}$ and $\lprob^{X}_{2}$
from $\myset{P}_{X}$, note that, for $i=1,2$ and any $t\in\R$,
\[
\inf_{\lprob\in\myset{P}}\lexpt[\cos(tX)]\leq\lexpt_{\lprob_{i}}[\cos(tX)]\leq\sup_{\lprob\in\myset{P}}\lexpt[\cos(tX)],
\]
and the two ends are equal due to $\amb[\cos(tX)]=0$, so
\[
\lexpt_{\lprob_{1}}[\cos(tX)]=\lexpt_{\lprob_{2}}[\cos(tX)]\quad\text{for any }t\in\R.
\]
The same argument holds for $\sin(tX)$. By considering the characteristic
function, we get
\begin{align*}
\lexpt_{\lprob_{1}}[\eu^{\iu tX}] & =\lexpt_{\lprob_{1}}[\cos(tX)+\iu\sin(tX)]\\
 & =\lexpt_{\lprob_{1}}[\cos(tX)]+\iu\lexpt_{\lprob_{1}}[\sin(tX)]\\
 & =\lexpt_{\lprob_{2}}[\cos(tX)]+\iu\lexpt_{\lprob_{2}}[\sin(tX)]\\
 & =\lexpt_{\lprob_{2}}[\eu^{\iu tX}].
\end{align*}
Namely, the two distribution laws $\lprob^{X}_{1}$ and $\lprob^{X}_{2}$
agree on the characteristic function, so $\lprob^{X}_{1}=\lprob^{X}_{2}$
and $\myset{P}_{X}$ is a singleton.
\end{proof}

\begin{rem}
\label{rem:amb-cos-sin-multi}
\ref{thm:amb-cos-sin} extends directly to the multivariate setting.
If $X$ takes values in $\R^d$, then $X$ has no distributional uncertainty
if and only if
\[
\amb[\cos(\langle t,X\rangle)]
=
\amb[\sin(\langle t,X\rangle)]
=
0,
\qquad \text{for all } t\in\R^d,
\]
where $\langle t,X\rangle$ denotes the inner product of $t$ and $X$.
The proof follows from the same argument, using the uniqueness of
multivariate characteristic functions.
\end{rem}

Motivated by \ref{thm:amb-cos-sin}, we introduce the following
frequency-indexed measure of distributional ambiguity.

\begin{defn}[Ambiguity spectrum]
\label{defn:amb-spectrum}
For a random variable $X$, define
\[
C_X(t)\coloneqq\amb[\cos(tX)],
\qquad
S_X(t)\coloneqq\amb[\sin(tX)],
\qquad t\in\R.
\]
The family
\[
\bigl\{(C_X(t),S_X(t)):t\in\R\bigr\}
\]
is called the \emph{ambiguity spectrum} of $X$, where $t$ is the \emph{frequency}. We refer to $C_X$
and $S_X$ as its cosine and sine components, respectively.
\end{defn}

\begin{rem}[Multivariate extension]
\label{rem:amb-spectrum-extensions}
For an $\R^d$-valued random vector $X$, the ambiguity spectrum
extends naturally by defining
\[
C_X(t)\coloneqq\amb[\cos(\langle t,X\rangle)],
\qquad
S_X(t)\coloneqq\amb[\sin(\langle t,X\rangle)],
\qquad t\in\R^d,
\]
where $\langle t,X\rangle$ denotes the Euclidean inner product
and $t$ is the frequency vector.
In this paper, we focus on the ambiguity spectrum with $d=1$.
\end{rem}

By \ref{thm:amb-cos-sin}, the ambiguity spectrum provides a
direct way to visualize distributional uncertainty: an
identically zero spectrum characterizes distributional
certainty, while any nonzero component indicates
distributional uncertainty.
Here, `spectrum' refers to the ambiguity detected by
Fourier test functions across frequencies, which should be distinct from spectral density or related concepts in classical
spectral analysis, although potential connections merit
further investigation.

\begin{rem}
\label{rem:amb-spectrum-symmetry}
We list two basic facts related to the ambiguity spectrum.
First,
$
C_X(0)=S_X(0)=0,
$
so both components pass through the origin. Second, both are even
functions of $t$. Indeed,
\[
C_X(-t)
=
\amb[\cos(-tX)]
=
\amb[\cos(tX)]
=
C_X(t),
\]
and, by the absolute homogeneity of $\amb$,
\[
S_X(-t)
=
\amb[\sin(-tX)]
=
\amb[-\sin(tX)]
=
\amb[\sin(tX)]
=
S_X(t).
\]
Hence the ambiguity spectrum is \emph{symmetric} in $t$ and is completely
determined by its values for $t>0$. In particular, it is sufficient
to consider $t>0$ in \ref{thm:amb-cos-sin}. %
We therefore plot only non-negative frequencies in the following illustrations.
\end{rem}

\begin{rem}
The ambiguity spectrum provides a way to visualize
distributional uncertainty, but it does \emph{not} in general
characterize the distribution of a random variable.
In particular, a nonzero spectrum indicates the presence
of distributional uncertainty, while a vanishing spectrum
characterizes distributional certainty.
Moreover, equality of ambiguity spectra is a \emph{necessary}
condition for identical distributions:
\[
X\eqdistn Y
\quad\Longrightarrow\quad
X\eqamb Y
\quad\Longrightarrow\quad
(C_X(t),S_X(t))=(C_Y(t),S_Y(t))
\quad\text{for all }t\in\R.
\]
Consequently, any difference between the ambiguity spectra
of $X$ and $Y$ implies that they are not identically
distributed, revealing differences in their underlying
distributional uncertainty sets $\myset{P}_X$ and
$\myset{P}_Y$.
\end{rem}

The following example illustrates how the ambiguity
spectrum reflects different features of the
underlying uncertainty set.

\begin{eg}
\label{eg:dirac-spectrum}
Recall the set of Dirac measures in \ref{eg:dirac-null-space}.
Let $S=\{a,b\}$ with $a<b$, so that
$\myset{P}_X=\{\delta_a,\delta_b\}$ and
$\ambfn_X[\varphi]=\abs{\varphi(a)-\varphi(b)}$.
Write $m=(a+b)/2$ and $r=(b-a)/2>0$.
Then the ambiguity spectrum is
\[
C_X(t)=\abs{\cos(ta)-\cos(tb)}
=2\abs{\sin(mt)\sin(rt)},
\]
\[
S_X(t)=\abs{\sin(ta)-\sin(tb)}
=2\abs{\cos(mt)\sin(rt)}.
\]
In particular,
\[
C_X^2(t)+S_X^2(t)=4\sin^2(rt),
\]
which determines $r$ through its fundamental period.
Moreover, whenever $\sin(rt)\ne0$,
\[
\frac{C_X^2(t)}{C_X^2(t)+S_X^2(t)}
=\sin^2(mt),
\]
which determines $\abs{m}$.
Thus, the spectrum identifies the two mass points
up to reflection about the origin.
Indeed, if $\myset{P}_Y=\{\delta_{-a},\delta_{-b}\}$,
then $X$ and $Y$ have identical ambiguity spectra,
although their distributions under $\myset{P}$ differ
unless $a=-b$.
\end{eg}

\begin{figure}[tbp]
  \centering
\includegraphics[width=0.8\linewidth]{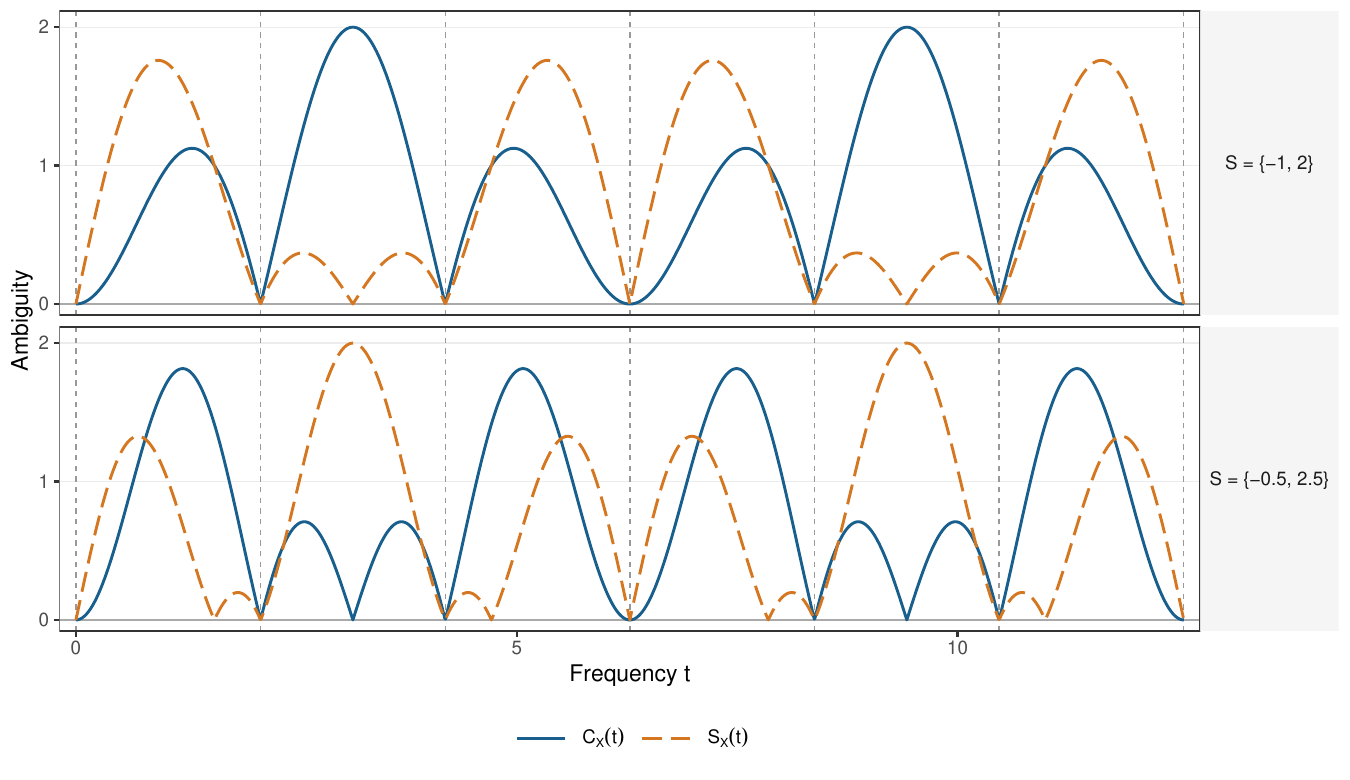}
\caption{
  Ambiguity spectra for the two-point Dirac families
  $\{\delta_a,\delta_b\}$ with
  $(a,b)=(-1,2)$ (top panel) and
  $(-0.5,2.5)$ (bottom panel).
  The solid and dashed curves represent the cosine
  ambiguity $C_X(t)$ and sine ambiguity $S_X(t)$,
  respectively.
  Both configurations have the same half-distance
  $r=1.5$, and the vertical dashed lines mark
  their common zeros at $t=2k\pi/3$ with
  integer $k$.
  Their different midpoints give rise to
  distinct oscillatory patterns.
}
\label{fig:dirac-ambiguity-spectrum}

\end{figure}

The zeros of the ambiguity spectrum also provide
information about the underlying uncertainty set.
They are directly related to the ambiguity null space introduced in \ref{subsec:amb-null-space}.
In \ref{eg:dirac-spectrum}, the common zeros of $C_X(t)$
and $S_X(t)$ occur at $t=k\pi/r$ with non-negative integer $k$;
additional zeros of the individual components
depend on $m$.
These patterns are illustrated
in \ref{fig:dirac-ambiguity-spectrum}, where
the two configurations have the same separation
between their support points but different
midpoints.

\subsection{Ambiguity spectra of normal distributions}
\label{subsec:amb-spec-normals}

We further illustrate the ambiguity spectrum by comparing three notions of
normal distribution: the classical normal, the $\M$-normal (\ref{defn:M-normal}), and the
$G$-normal (\ref{defn:G-normal}), where the latter two have distributional uncertainty.
Throughout this section, we take $\sigma^2=1$ for the
classical normal distribution and use the variance interval
$\varI=[0.5,1]$ for the $\M$-normal and $G$-normal distributions.

\paragraph*{Classical normal}
Let $X\sim\CN(0,\sigma^2)$. Its characteristic function is
$\lexpt[\eu^{\iu tX}]=\exp(-\frac{1}{2}\sigma^2t^2)$, so
\[
\lexpt[\cos(tX)]
=\exp\left(-\frac{1}{2}\sigma^2t^2\right),
\qquad
\lexpt[\sin(tX)]=0.
\]
Since $X$ follows a classical distribution, the upper and lower
expectations coincide, yielding $C_X(t)=S_X(t)=0$ for all $t\in\R$.

\paragraph*{$\M$-normal}
Let $X\sim\MN(0,\varI)$. By definition of the $\M$-normal, for any $\varphi\in\fspacedef$,
\[
\expt[\varphi(X)]
=
\sup_{\sigma\in\sdInt}\lexpt[\varphi(Z_\sigma)],
\qquad
Z_\sigma\sim\CN(0,\sigma^2).
\]
Since each $Z_\sigma$ is symmetric about zero,
$\lexpt[\sin(tZ_\sigma)]=0$, and hence $S_X(t)=0$ for all $t\in\R$.
For the cosine component,
$\lexpt[\cos(tZ_\sigma)]
=\exp(-\frac{1}{2}\sigma^2t^2)$, which is decreasing in $\sigma$
for each fixed $t\neq0$. Therefore,
\[
\expt[\cos(tX)]
=
\exp\left(-\frac{1}{2}\sdl^2t^2\right),
\qquad
-\expt[-\cos(tX)]
=
\exp\left(-\frac{1}{2}\sdr^2t^2\right),
\]
and consequently
\[
C_X(t)
=
\exp\left(-\frac{1}{2}\sdl^2t^2\right)
-
\exp\left(-\frac{1}{2}\sdr^2t^2\right),
\qquad
S_X(t)=0.
\]
Thus, unlike the classical normal case, the $\M$-normal has a
nonzero cosine component of the ambiguity spectrum whenever
$\sdl<\sdr$ and $t\neq0$, while its sine component remains zero.

\paragraph*{$G$-normal}
When $X$ follows the $G$-normal distribution $\GN(0,\varI)$,
the computation of $\expt[\varphi(X)]$ is less straightforward
than in the $\M$-normal case, due to the larger representing
family of probability measures arising from adapted volatility
processes; see \ref{eq:G-normal-uncertainty-set}.
In fact, the $G$-normal expectation is no less than the corresponding $\M$-normal expectation (\cite{li2026mstructure}, Remark 3.2).
Consequently, the ambiguity under the $G$-normal
distribution is no less than that under the corresponding $\M$-normal
distribution. For test functions that are neither convex nor concave,
including $\cos(tx)$ and $\sin(tx)$ in general, this inequality can
be strict. For illustrative purposes, we compute the upper and lower
expectations of $\cos(tX)$ and $\sin(tX)$ numerically by solving the
associated $G$-heat equation \ref{eq:G-heat-eq} over a grid of $t$.

\begin{figure}[tbp]
    \centering
    \includegraphics[width=0.75\linewidth]{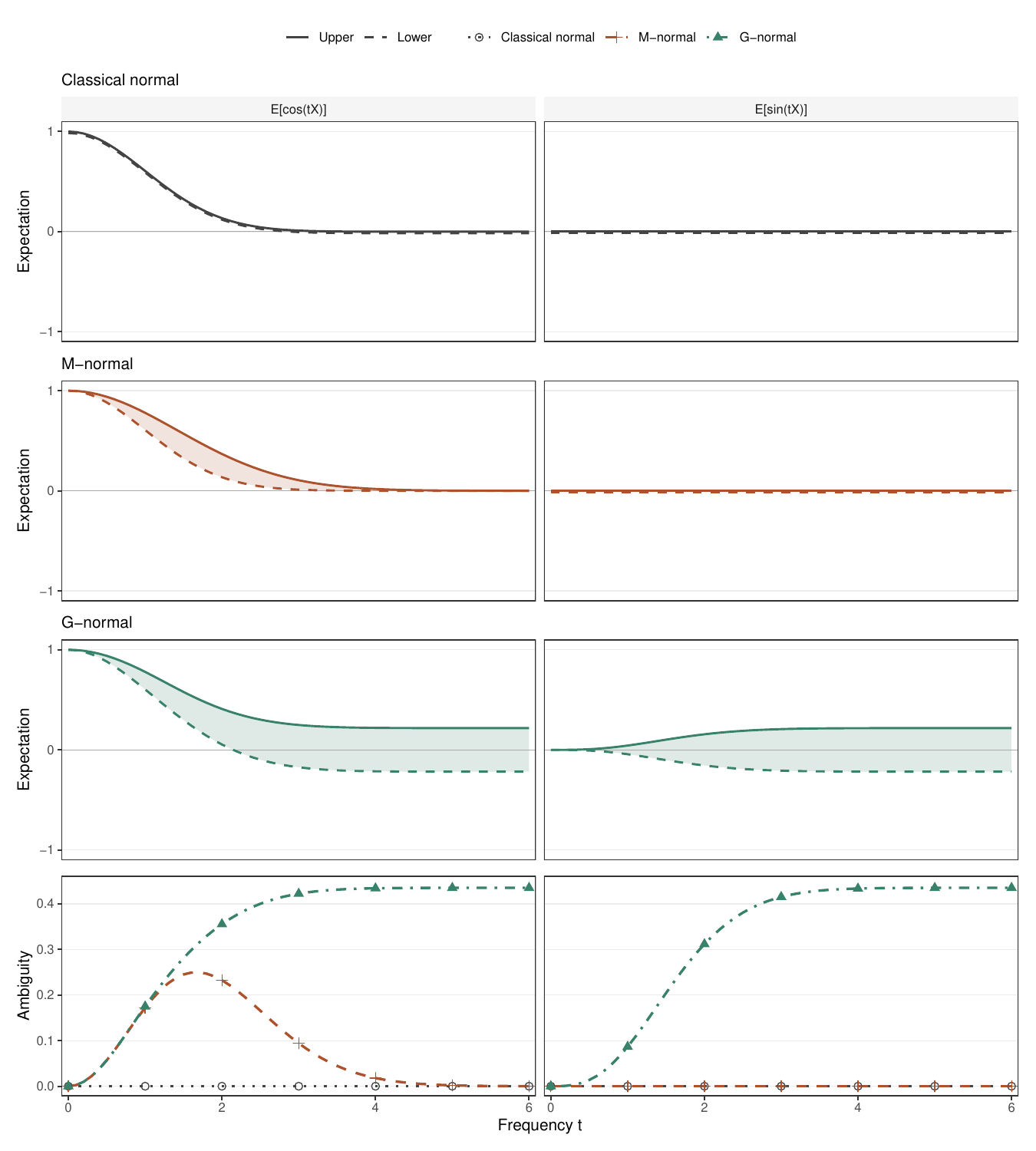}
    \caption{Upper and lower expectations and the corresponding ambiguity
for the classical normal, $\mathcal{M}$-normal, and $G$-normal
distributions. The left and right columns correspond to
$\cos(tX)$ and $\sin(tX)$, respectively. The width of each
shaded band represents the ambiguity plotted in the bottom row.}
    \label{fig:amb-normal-expectation-strips}
\end{figure}

\ref{fig:amb-normal-expectation-strips} shows the resulting
ambiguity spectra for the three notions of normal distribution. For
the classical normal distribution, the upper and lower expectations
coincide for both test functions, so both components of the ambiguity
spectrum vanish. For the $\M$-normal distribution, ambiguity appears
in the cosine component, while the sine component remains zero. For
the $G$-normal distribution, both components exhibit nonzero ambiguity
over the displayed range of $t$, with ambiguity no less than that of
the corresponding $\M$-normal distribution. In particular, the
nonzero sine component highlights a distinction from the $\M$-normal
case. The ambiguity spectrum therefore provides a direct way to
visualize not only the presence of distributional uncertainty, but
also how that uncertainty manifests differently across these three
settings.

\begin{rem}
The ambiguity spectra should be distinguished from \emph{density}
representations. While the classical normal distribution has its
usual probability density, upper and lower densities provide a way
to describe distributions under uncertainty. For the $G$-normal
distribution, an upper density derived from the upper distribution
function is given in \cite{peng2020improving}; for the $\M$-normal
distribution, upper and lower densities are provided in Section~7.3
of \cite{li2022statistical}.
In contrast, the ambiguity spectra describe distributional uncertainty
through the Fourier test functions $\cos(tX)$ and $\sin(tX)$, with
frequency $t$ rather than state variable $x$ as the horizontal axis.
\end{rem}

\subsection{Ambiguity spectrum of filtered log returns}
\label{subsec:amb-spec-log-return}

The uncertainty set associated with log returns is important in robust
risk prediction; for example, its specification plays a central role
in the construction of $G$-value-at-risk ($G$-VaR) \citep{peng2020improving}.
Motivated by
this connection, we use the ambiguity spectrum to explore the
distributional uncertainty of AR(1)-filtered S\&P 500 log returns.
In particular, we overlay the empirical ambiguity spectrum with the
classical-normal, $\M$-normal, and $G$-normal spectra studied above and
compare their qualitative features.
The purpose of this comparison is exploratory: the three normal models
serve as reference patterns for examining the ambiguity spectrum of
log returns and thereby provide further insight into their underlying
uncertainty structure.

\paragraph*{Data preparation}
Following the data preparation procedure of
\cite{peng2020improving},
we consider the daily S\&P 500 index series from January 3, 2000
to February 7, 2018, comprising $4554$ closing-price observations.

Let $Z_i$ denote the daily index level and define the
log return by
$
r_i=100(\log Z_i-\log Z_{i-1}).
$
To reduce linear serial dependence, we fit an AR(1) model
without an intercept,
\[
r_i=\beta r_{i-1}+X_i,
\]
and obtain the residuals
$
X_i=r_i-\widehat{\beta}r_{i-1}
$,
where $\widehat{\beta}$ is the estimated AR(1) coefficient.
We refer to the resulting sequence
$\{X_i\}_{i=1}^N$ as the
\emph{filtered log returns}, which form the basis of the subsequent analysis.

\paragraph*{Empirical ambiguity spectrum}
Given the data sequence $\{X_i\}_{i=1}^N$ and a window size $n$,
we consider overlapping windows with step size one. Letting
$m=N-n+1$ denote the number of windows, for a test function $\varphi$,
define
\[
\bar{\varphi}_j
=
\frac{1}{n}\sum_{i=j}^{j+n-1}\varphi(X_i),
\qquad j=1,\ldots,m.
\]
Motivated by the max-mean estimation approach of
\cite{jin2021optimal}, we define the empirical ambiguity width under the test function $\varphi$ as the
range of these window averages:
\[
\widehat{\amb}_n[\varphi(X)]
\coloneqq
\max_{1\leq j\leq m}\bar{\varphi}_j
-
\min_{1\leq j\leq m}\bar{\varphi}_j.
\]
Theoretical results on the asymptotic behavior of related max-mean
estimators, using non-overlapping blocks, can be found in
\cite{fang2019limit}.
For the present illustration, we instead use
overlapping windows with step size one, which provide a finer scan of
the observed sequence and its extreme local averages, which is also consistent with the practice in \cite{peng2020improving}.
 The overlapping construction is used here for empirical illustration; its asymptotic properties are beyond the scope of the present paper.
 The empirical cosine and sine ambiguity spectra are
\[
\widehat C_n(t)
=
\widehat{\amb}_n[\cos(tX)],
\qquad
\widehat S_n(t)
=
\widehat{\amb}_n[\sin(tX)].
\]
For the numerical evaluation, we use the
scale-normalized frequency $u=t\widehat{\sigma}$,
and
evaluate the spectra at $t=u/\widehat{\sigma}$ for
$u=0,0.1,\ldots,6$, where $\widehat{\sigma}^2$ is the
full-sample variance of the residuals, computed with
denominator $N-1$. This dimensionless frequency is invariant under
a positive rescaling of the residuals, such as the factor $100$ in the
log returns. Equivalently, $\cos(tX)=\cos(uX/\widehat{\sigma})$,
so frequency is measured relative to the scale $\widehat{\sigma}$.
Numerically,
$\widehat{\sigma}\approx1.210$
so that $t\in[0,4.958]$.

\begin{figure}[tbp]
    \centering
 \includegraphics[width=0.9\linewidth]{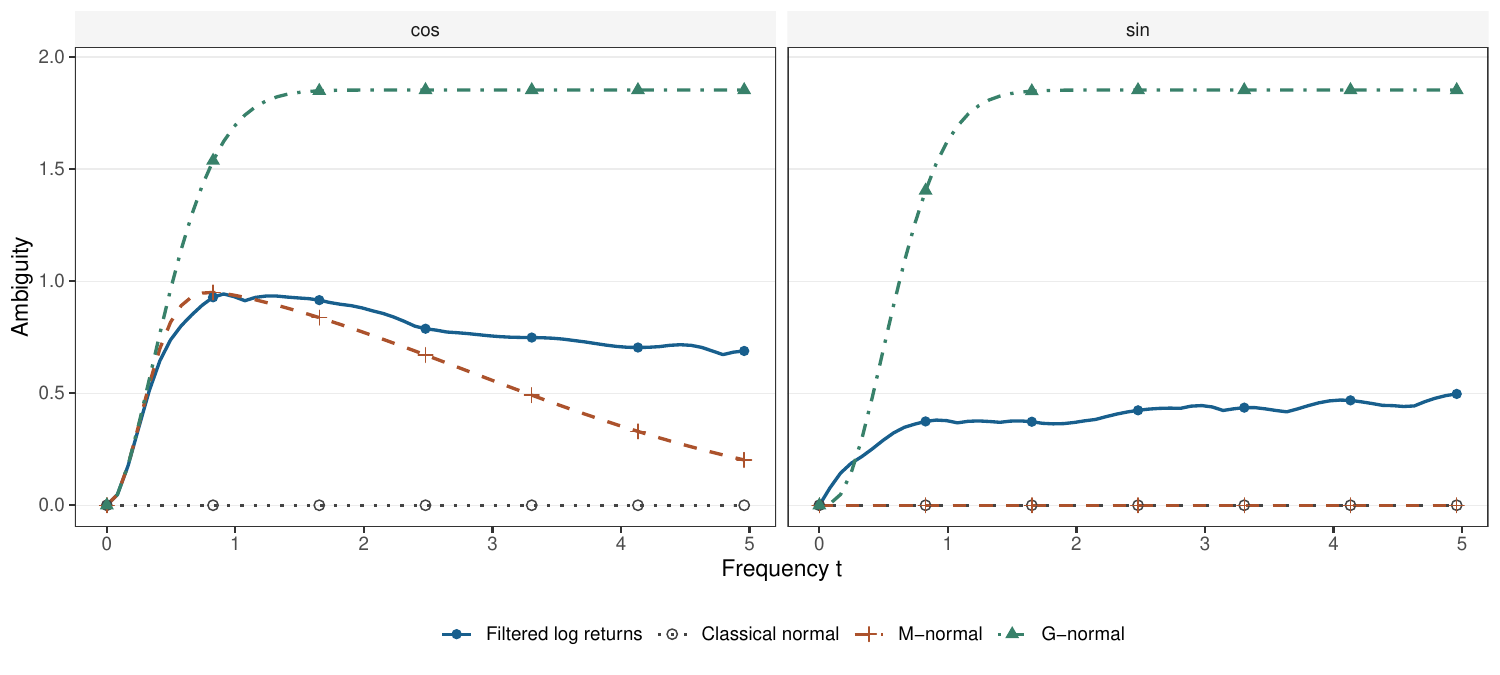}
 \caption{Comparison of the empirical ambiguity spectrum of the
filtered S\&P~500 log returns with the three population normal
benchmarks, using window size $n=101$ and step size one. The
$\M$-normal and numerical $G$-normal benchmarks use the variance
interval calibrated from the rolling-window sample variances.
The cosine and sine components are shown in the left and right
panels, respectively.}
    \label{fig:amb-spec-log-return}
\end{figure}

\begin{figure}[tbp]
    \centering
\includegraphics[width=0.9\linewidth]{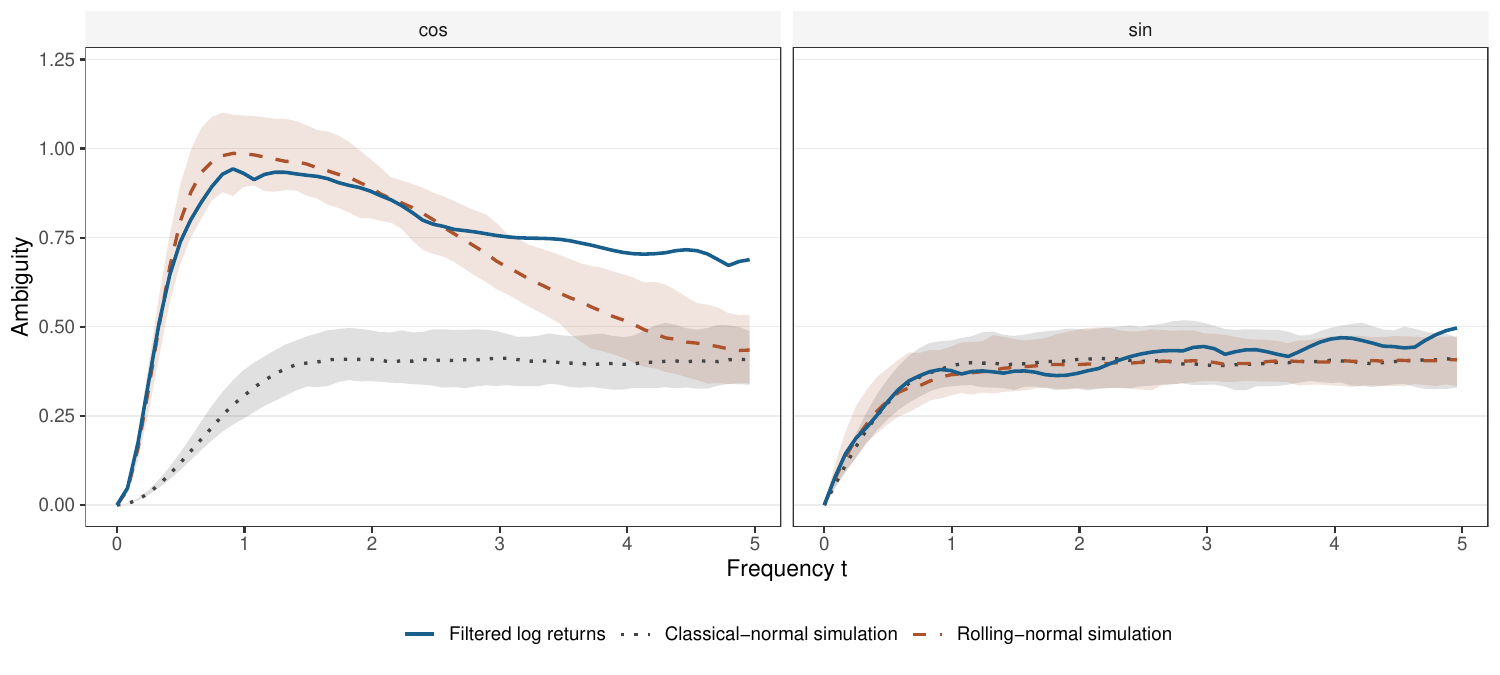}
\caption{Sampling variability of the empirical ambiguity spectrum for
$n=101$. The observed spectrum of the filtered S\&P~500 log returns is
compared with the classical-normal and rolling-normal simulation
benchmarks. Benchmark curves show the median across $B=100$ simulated
paths, and the shaded regions show the corresponding pointwise 95\%
Monte Carlo envelopes. The cosine and sine components are shown in the
left and right panels, respectively.}

    \label{fig:amb-spec-log-return-sample}
\end{figure}

We next describe the construction of the two main comparisons (\ref{fig:amb-spec-log-return,fig:amb-spec-log-return-sample}) before turning to the interpretation of results.

\paragraph*{Comparison with the normal benchmarks}
We compare the empirical ambiguity spectrum of the filtered log returns
with those of the three normal benchmarks introduced in
\ref{subsec:amb-spec-normals}.
We consider three window sizes, $n=51,101,151$, to assess the
sensitivity of the empirical ambiguity spectrum to window length.
The comparison for $n=101$ is shown in \ref{fig:amb-spec-log-return}.

For each window size $n$, we use the range of rolling-window sample
variances to specify the variance uncertainty interval $\varI$
for the $\M$-normal and $G$-normal benchmarks.
Specifically, we choose odd window sizes $n=2h+1$ so that each
window has an observed midpoint. Define
\begin{equation}
\bar X_{i,n}
=\frac 1n\sum_{k=i-h}^{i+h}X_k,
\qquad
\widehat\sigma_{i,n}^{\,2}
=\frac1{n-1}\sum_{k=i-h}^{i+h}(X_k-\bar X_{i,n})^2,
\quad h+1\leq i\leq N-h.
\label{eq:rolling-est}
\end{equation}
These are the same complete windows used to construct the empirical
spectrum, now indexed by their midpoints.
The resulting variance uncertainty interval is
\[
	\varI=
\left[
\min_{h+1\leq i\leq N-h}\widehat\sigma_{i,n}^{\,2},
\,
\max_{h+1\leq i\leq N-h}\widehat\sigma_{i,n}^{\,2}
\right].
\]
\numhighlight{For $n=101$, the estimated variance interval is
approximately $[0.130,14.547]$.}

We use this interval for both the $\M$-normal and $G$-normal
benchmarks. The classical benchmark is
$\CN(0,\widehat{\sigma}^2)$, where $\widehat{\sigma}^2$
is the full-sample variance of the filtered residuals,
and has zero population ambiguity.
The three benchmark spectra are computed as in
\ref{fig:amb-normal-expectation-strips}.

\paragraph*{Sampling variability}
Even when the population ambiguity is zero, the empirical ambiguity
spectrum may be nonzero due to fluctuations in the window averages.
To assess this sampling variability, we compare the observed spectrum
with two simulation benchmarks for $n=101$ in
\ref{fig:amb-spec-log-return-sample}.
For each benchmark, we generate $B=100$ independent paths of length $N$.

\begin{figure}[tbp]
    \centering
    \includegraphics[width=0.8\linewidth]{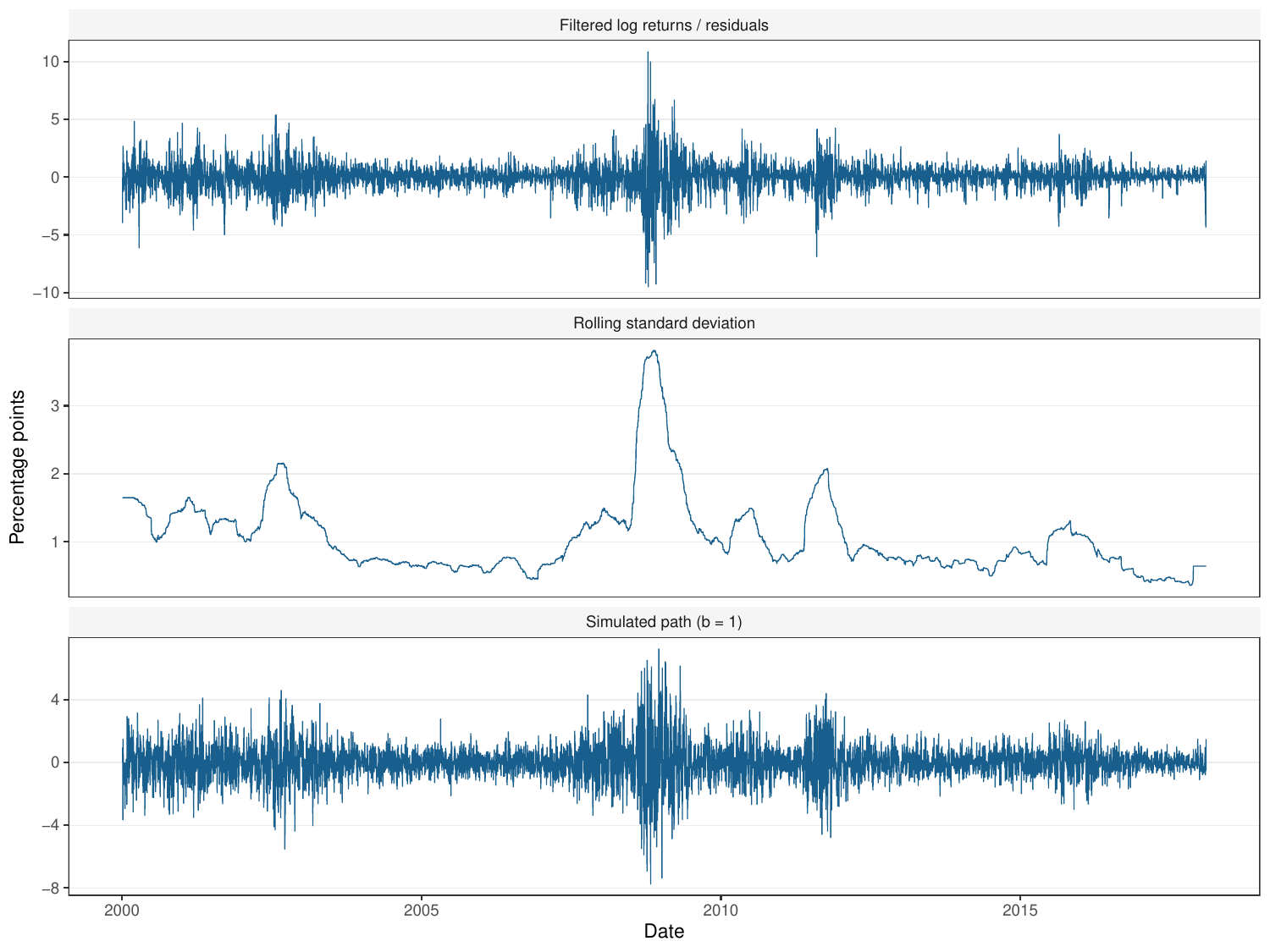}
    \caption{Construction of the rolling-variance normal simulation
    for $n=101$. From top to bottom: filtered S\&P~500 log returns
    $X_i$; estimated rolling standard deviations
    $\widehat\sigma_{i,101}$; and one simulated path
    $X_{i,101}^*=\widehat\sigma_{i,101}\varepsilon_i$.
    The panels share the same calendar dates but have separate
    vertical scales. The simulated path illustrates a single
    realization; the Monte Carlo envelopes are based on $B=100$
    independent realizations.}
    \label{fig:amb-log-return-rolling-construction}
\end{figure}

The classical benchmark consists of independent observations from
$\CN(0,\widehat\sigma^2)$.
For the rolling-variance normal benchmark, we use the fitted variance profile
from \ref{eq:rolling-est}, holding the boundary estimates constant to cover
all $N$ observations. Conditional on this profile, each path consists of
independent draws $X_{i,n}^*=\widehat\sigma_{i,n}\varepsilon_i$ with
$\varepsilon_i\sim\CN(0,1)$, repeated independently $B$ times.
\ref{fig:amb-log-return-rolling-construction} illustrates the construction
for $n=101$, from the filtered log returns to the estimated rolling
standard deviations and a simulated path.

This construction serves as a simulation proxy for the variance
uncertainty associated with the $\M$-normal benchmark, using
changes in variance to mimic its uncertainty structure.
The connection is further illustrated by comparing the
sample-level cosine ambiguity spectrum from the simulation
(the left panel of \ref{fig:amb-spec-log-return-sample})
with the population-level $\M$-normal cosine spectrum in
\ref{fig:amb-spec-log-return}.

The fitted variances are held fixed across replications, and the same
overlapping-window construction and frequency grid as for the observed
data are applied to each simulated path. At each frequency, we report
the median empirical ambiguity spectrum together with the pointwise
95\% Monte Carlo envelope, given by the empirical 2.5\% and 97.5\%
quantiles across the $B$ replications. These envelopes describe
sampling variability conditional on the fitted variance structures;
they do not account for variance-estimation uncertainty or provide
simultaneous coverage over frequencies.

\paragraph*{Interpretation}
Our interpretation focuses on the results for $n=101$ shown in
\ref{fig:amb-spec-log-return,fig:amb-spec-log-return-sample}.
The main qualitative patterns discussed below also hold for $n=51$ and
$n=151$, with the corresponding results provided in \ref{sec:ap-amb-spec}.

We first consider the cosine ambiguity spectrum. From
\ref{fig:amb-spec-log-return}, the empirical cosine spectrum of the
filtered log returns first increases and then shows an overall decline.
The $\M$-normal benchmark also shows a declining pattern, whereas the
numerical $G$-normal benchmark does not show a comparable decline over
the displayed frequency range. The empirical cosine spectrum declines
slightly more slowly than the $\M$-normal benchmark. Thus, its shape
is closer to the $\M$-normal benchmark, but with slightly greater
persistence.
Further investigation of the distributional features underlying the slower decay of the empirical cosine ambiguity spectrum is left for future research.

To further account for sampling variability, we compare the empirical
spectra with the classical-normal and rolling-normal simulations in
\ref{fig:amb-spec-log-return-sample}. The classical-normal simulation
has nonzero empirical ambiguity due to sampling variability, but its
cosine widths are substantially smaller than those of the filtered log
returns and the rolling-normal simulation. At the sample level, the
rolling-normal simulation shows a decay pattern similar to the
$\M$-normal benchmark, while the cosine spectrum of the filtered log
returns again declines slightly more slowly. At larger displayed
frequencies, it also lies above the pointwise Monte Carlo envelope of
the rolling-normal simulation.

For the sine ambiguity spectrum, \ref{fig:amb-spec-log-return} shows
positive empirical ambiguity for the filtered log returns. However,
both the classical normal and centered $\M$-normal benchmarks have zero
population sine ambiguity, while their simulated empirical spectra are
positive due to sampling variability. From
\ref{fig:amb-spec-log-return-sample}, most of the sine spectrum of the
filtered log returns is within the ranges produced by the simulations.
Thus, much of its positive empirical width is compatible with sampling
variability. At larger frequencies (roughly $t>3$), we also observe
a slight upward separation of the sine spectrum of the filtered log
returns.
This may indicate a slight departure from zero population sine ambiguity, but
a formal statistical analysis is needed to assess this possibility.

Overall, the cosine ambiguity spectrum shows the clearer pattern: the
filtered log returns exhibit a decay similar to the $\M$-normal
benchmark, but at a slightly slower rate over the displayed frequency
range. The sine ambiguity is largely compatible with sampling
variability under zero population sine ambiguity, with a possible departure at larger frequencies that warrants further investigation.

These spectral comparisons alone do not establish an ordering
or inclusion of the underlying uncertainty sets.
Nevertheless, they illustrate how
the ambiguity spectrum can provide \emph{guidance} on possible \emph{features}
of the underlying uncertainty structure, thereby suggesting directions
for more targeted theoretical and statistical analysis.

\paragraph*{Scope and further directions}
A natural next step is to develop statistical tests for
\[
H_0:\amb[\varphi(X)]=0
\qquad\text{versus}\qquad
H_1:\amb[\varphi(X)]>0,
\]
including cosine and sine probes. A preliminary treatment %
is given in
Chapter~5 of \cite{li2022statistical}.
This requires a systematic study of the statistical properties
of ambiguity width estimators, including the effects of window size
on estimation and interpretation, beyond the present
simulation comparisons.

Further directions include investigating richer uncertainty
structures with more general volatility dynamics or heavy-tailed
innovations. While the present analysis focuses on uncertainty
in the innovation distribution under a fixed AR(1) fit,
a natural extension is to incorporate uncertainty in the
time-series model parameters and examine how these different
sources of uncertainty affect the ambiguity spectrum.
More broadly, the goal is to use the spectrum to guide the
identification of plausible uncertainty structures,
rather than merely to fit the observed spectral curves.

\section{Conclusions} \label{sec:conclusion-discussions}

In this paper, we have introduced and studied the ambiguity
operator under sublinear expectations. We have established its
basic properties and representations, examined its behavior
under common operations, and investigated distributional
ambiguity through transformations of random variables.
We have also introduced the ambiguity null space and
ambiguity spectrum to further examine the structure of
distributional uncertainty. In particular, the ambiguity
operator makes certain departures from linearity explicit,
including those associated with scaling and addition,
and identifies conditions under which familiar linear
expectation identities are recovered. Together, these
results illustrate how a simple operator provides a
convenient language for studying model uncertainty and
makes the distinction between linear and sublinear
expectations more transparent.

When applied to transformations of random variables,
the ambiguity operator provides a directional view (\ref{fig:ambiguity-directional-width})
of distributional uncertainty, measuring how expected
values vary across the representing probability measures
along test-function directions.
In particular,
it reveals that certain transformations of a random variable
may have zero ambiguity even when its underlying distribution is uncertain. The ambiguity null space identifies these
directions and forms a linear subspace on which the sublinear
distribution functional becomes linear. This illustrates
how linear structure can be retained within the framework
of sublinear expectations, allowing us to also leverage linear-space methods to further investigate distributional uncertainty.

The ambiguity spectrum further illustrates how a structured
family of test functions can reveal different aspects of
distributional uncertainty. The theoretical examples involving
classical, $\M$-normal, and $G$-normal distributions, together
with the empirical illustration using filtered financial
returns, demonstrate how different uncertainty structures
may produce distinct spectral patterns.
Although the spectrum does not generally characterize
the underlying uncertainty set, it may offer guidance
for investigating its features. In particular,
differences in ambiguity spectra reveal differences in
the underlying distributional uncertainty sets, providing
useful information about their structure.

The present study also suggests several directions for further research. One is to investigate other families of test functions and their ability to reveal features of distributional uncertainty, together with statistical methods for estimating and testing ambiguity, particularly under distributional shifts. Another is to extend the analysis to multivariate and dynamic settings, examining how ambiguity behaves in stochastic processes and evolves as the underlying uncertainty sets change over time.

More broadly, the directional-width viewpoint of the ambiguity operator, along with the ambiguity spectrum, may provide further insight into the geometry and structure of distributional uncertainty sets.
A more systematic understanding of these features may help clarify how the choice and design of uncertainty sets affect robust optimization, prediction, and decision-making.

\FloatBarrier
\appendix
\crefalias{section}{appendix}

\section{Proofs}
\label{sec:pf}

\subsection{Proofs in \ref{subsec:test-fn-space}}
\label{subsec:pf-test-fn-space}

Throughout this subsection, the domain $\myset{H}$
of $\expt$ is given by \ref{eq:H-L1}.
In particular, if $\abs{U}\leq V$ for some
$V\in\myset{H}$, then $U\in\myset{H}$.

Let $p\geq1$ be an integer,
and let $\abs{z}$ denote the Euclidean norm of $z\in\R^d$.
For $n\geq1$, define the coordinatewise truncation
\[
T_n(z)\coloneqq
\bigl((-n)\vee(z_i\wedge n)\bigr)_{i=1}^d.
\]
Write $z_n\coloneqq T_n(z)$,
$d_n(z)\coloneqq\abs{z-z_n}$, and
$\varphi_n(z)\coloneqq\varphi(z_n)$
for any $\varphi:\R^d\to\R$.

Recall that $\varphi$ satisfies the polynomial-growth
Lipschitz condition of growth order $p$ if, for some
$C_\varphi>0$ and all $z,z'\in\R^d$,
\begin{equation}
\abs{\varphi(z)-\varphi(z')}
\leq C_\varphi
\bigl(1+\abs{z}^{p-1}+\abs{z'}^{p-1}\bigr)
\abs{z-z'}.
\label{eq:ext-fn-growth}
\end{equation}
In particular, $\abs{\varphi(z)}\leq C(1+\abs{z}^p)$.
Throughout the proofs, $C>0$ denotes a generic constant
that may change from line to line but is independent of $n$.

\begin{lem}[Truncation of test functions]
\label{lem:trunc-fn-b-lip}
For any $\varphi\in\fspace(\R^d)$,
we have $\varphi_n\in\fspacedef(\R^d)$.
\end{lem}

\begin{proof}
The map $T_n$ is bounded and $1$-Lipschitz.
Since $\varphi\in\fspace(\R^d)$, its restriction
to $[-n,n]^d$ is bounded and Lipschitz.
Hence $\varphi_n=\varphi\circ T_n$ is bounded
and Lipschitz on $\R^d$.
\end{proof}

We recall two useful inequalities. First,
by subadditivity and monotonicity,
\begin{equation}
\abs{\expt[U]-\expt[V]}
\leq\expt[\abs{U-V}].
\label{eq:abs-est}
\end{equation}
Second, the sublinear expectation satisfies the H\"older inequality
\begin{equation}
\expt[\abs{UV}]
\leq
\expt[\abs{U}^r]^{1/r}
\expt[\abs{V}^s]^{1/s},
\label{eq:ext-holder}
\end{equation}
for $r,s>1$ satisfying $1/r+1/s=1$,
whenever the expectations are well-defined.

Since $T_n$ is the Euclidean projection
onto $[-n,n]^d$, which contains the closed
ball of radius $n$, we have
\begin{equation*}
d_n(z)\leq(\abs{z}-n)^+,
\qquad
d_n(z)^p\leq(\abs{z}^p-n^p)^+.
\end{equation*}
Consequently, if $Z$ satisfies
the $p$th-order tail integrability condition,
then
\begin{equation}
\delta_n(Z)
\coloneqq\expt[d_n(Z)^p]
\longrightarrow0.
\label{eq:ext-delta}
\end{equation}

\begin{lem}%
\label{lem:ext-trunc-conv}
Suppose a random vector $Z:\Omega \to \R^d$ satisfies the
$p$th-order tail integrability condition.
If $\varphi\in\fspace(\R^d)$ satisfies
\ref{eq:ext-fn-growth}, then
$
\expt[\abs{\varphi(Z)-\varphi_n(Z)}]
\longrightarrow0.
$
\end{lem}

\begin{proof}
Since $\abs{z_n}\leq\abs{z}$,
\ref{eq:ext-fn-growth} gives
\begin{equation}
\abs{\varphi(z)-\varphi_n(z)}
\leq C(1+\abs{z}^{p-1})d_n(z).
\label{eq:ext-trunc-est}
\end{equation}
For $p\geq2$, let $k=p-1$. By the
H\"older inequality,
\begin{align*}
\expt[\abs{\varphi(Z)-\varphi_n(Z)}]
&\leq C\expt[(1+\abs{Z}^k)d_n(Z)]\\
&\leq C\expt[(1+\abs{Z}^k)^{p/k}]^{k/p}
\delta_n(Z)^{1/p}
\longrightarrow0,
\end{align*}
since $\expt[\abs{Z}^p]<\infty$ and
$\delta_n(Z)\to0$.
For $p=1$, the convergence follows directly from
\ref{eq:ext-trunc-est} and $\delta_n(Z)\to0$.
\end{proof}

\begin{lem}[Joint tail integrability]
\label{lem:ext-joint-integrability}
If $X$ and $Y$
both satisfy the
$p$th-order tail integrability condition,
then $Z \coloneqq (X,Y)$ also satisfies this condition.
\end{lem}

\begin{proof}
Let $C_p\coloneqq2^{\max\{p/2-1,0\}}$.
Since $\abs{Z}^p\leq C_p(\abs{X}^p+\abs{Y}^p)$
and $\abs{X}^p,\abs{Y}^p\in\myset{H}$,
we have $\abs{Z}^p\in\myset{H}$.
Moreover, for any $\alpha>0$,
\[
\expt[(\abs{Z}^p-\alpha)^+]
\leq C_p\left(
\expt\left[
\left(\abs{X}^p-\frac{\alpha}{2C_p}\right)^+
\right]
+\expt\left[
\left(\abs{Y}^p-\frac{\alpha}{2C_p}\right)^+
\right]
\right).
\]
The right-hand side tends to zero as
$\alpha\to\infty$, completing the proof.
\end{proof}

\begin{proof}[Proof of \ref{thm:ext-fn-sp-eqdistn}]
For any $\varphi\in\fspace$ satisfying
\ref{eq:ext-fn-growth},
by \ref{lem:trunc-fn-b-lip},
$\varphi_n\in\fspacedef$.
Since $X\eqdistn Y$, we have
$
\expt_1[\varphi_n(X)]=\expt_2[\varphi_n(Y)]
$.
Hence, by \ref{eq:abs-est},
\[
\abs{\expt_1[\varphi(X)]-\expt_2[\varphi(Y)]}
\leq \expt_1[\abs{\varphi(X)-\varphi_n(X)}]
+\expt_2[\abs{\varphi(Y)-\varphi_n(Y)}]
\longrightarrow0,
\]
where the convergence follows from
\ref{lem:ext-trunc-conv}.
Therefore, $\expt_1[\varphi(X)]=\expt_2[\varphi(Y)]$.
\end{proof}

\begin{proof}[Proof of \ref{thm:ext-fn-sp-G-indep}]
For any $\varphi\in\fspace$ satisfying
\ref{eq:ext-fn-growth}, let
\[
h(x)\coloneqq\expt[\varphi(x,Y)],
\qquad
h_n(x)\coloneqq\expt[\varphi_n(x,Y)].
\]
Since $\varphi$ satisfies \ref{eq:ext-fn-growth},
we have
\[
\abs{h(x)-h(x')}
\leq C(1+\abs{x}^{p-1}+\abs{x'}^{p-1}
+\expt[\abs{Y}^{p-1}])\abs{x-x'}.
\]
Thus,
$
\abs{h(x)}
\leq C(1+\abs{x}^p+\expt[\abs{Y}^p]).
$
By \ref{eq:H-L1}, it follows that
$h(X)\in\myset{H}$.
Moreover, by \ref{lem:trunc-fn-b-lip}, $h_n$ is bounded and Lipschitz since
$\varphi_n\in\fspacedef$.
By $X\seqind Y$, we obtain
$\expt[\varphi_n(X,Y)]=\expt[h_n(X)]$.
Hence, by \ref{eq:abs-est},
\[
\abs{\expt[\varphi(X,Y)]-\expt[h(X)]}
\leq D_\varphi(n)+D_h(n),
\]
where
\[
\begin{aligned}
D_\varphi(n)
&\coloneqq\expt[\abs{\varphi(X,Y)-\varphi_n(X,Y)}],\\
D_h(n)
&\coloneqq\expt[\abs{h(X)-h_n(X)}].
\end{aligned}
\]
By \ref{lem:ext-joint-integrability} and
\ref{lem:ext-trunc-conv}, $D_\varphi(n)\to0$.

It remains to show that $D_h(n)\to0$.
For $p=1$, global Lipschitz continuity gives
\[
\abs{h(x)-h_n(x)}
\leq C\bigl(d_n(x)+\expt[d_n(Y)]\bigr),
\]
so $D_h(n)\to0$ follows from
\ref{eq:ext-delta}. For $p\geq2$, let $k=p-1$.
By \ref{eq:ext-fn-growth}, for any
$x\in\R^{d_1}$ and $y\in\R^{d_2}$,
\[
\abs{\varphi(x,y)-\varphi_n(x,y)}
\leq C(1+\abs{x}^k+\abs{y}^k)
\bigl(d_n(x)+d_n(y)\bigr).
\]
Consequently,
\begin{align*}
\abs{h(x)-h_n(x)}
&\leq C\bigl[
(1+\abs{x}^k+\expt[\abs{Y}^k])d_n(x)\\
&\qquad +(1+\abs{x}^k)\expt[d_n(Y)]
+\expt[\abs{Y}^k d_n(Y)]
\bigr].
\end{align*}
By \ref{eq:ext-holder} and
\ref{eq:ext-delta},
\[
\expt[d_n(Y)]
\leq\delta_n(Y)^{1/p},
\qquad
\expt[\abs{Y}^k d_n(Y)]
\leq C\delta_n(Y)^{1/p}.
\]
Evaluating the bound for $\abs{h(x)-h_n(x)}$
at $x=X$, taking expectation $\expt$, and
applying \ref{eq:ext-holder} again yields
\[
D_h(n)
\leq C\bigl(
\delta_n(X)^{1/p}+\delta_n(Y)^{1/p}
\bigr)\longrightarrow0.
\]
Together with $D_\varphi(n)\to0$,
this completes the proof.
\end{proof}

\begin{proof}[Proof of \ref{thm:ext-fn-sp-M-family}]
Suppose $X\sim f(\Lambda,\mathbb{P}_\eta)$.
On the canonical space $\R^d$ equipped with
the Borel $\sigma$-algebra, let $Y(\omega)=\omega$
and consider the family of probability measures
$
\myset{Q}\coloneqq
\{\mathbb{P}_{f(\lambda,\eta)}:\lambda\in\Lambda\}.
$
Let $\myset{H}'$ be the space constructed as in
\ref{eq:H-L1} with $\myset{Q}$ in place of
$\myset{P}$, and let
\begin{equation}
\expt'[U]\coloneqq
\sup_{\measure{Q}\in\myset{Q}}
\lexpt_{\measure{Q}}[U],
\qquad U\in\myset{H}'.
\label{eq:expt-M-represent}
\end{equation}
By the $\M$-family representation,
$X\eqdistn Y$ under $\expt$ and $\expt'$,
respectively.

We first verify the $p$th-order tail integrability
condition for $Y$.
For $K>0$, the function
$q_K(z)\coloneqq\abs{z}^p\wedge K$
belongs to $\fspacedef$.
By classical monotone convergence and $X\eqdistn Y$,
\[
\sup_{\measure{Q}\in\myset{Q}}
\lexpt_{\measure{Q}}[\abs{Y}^p]
=\sup_{K>0}\expt'[q_K(Y)]
=\sup_{K>0}\expt[q_K(X)]
\leq\expt[\abs{X}^p]<\infty.
\]
Hence, $\abs{Y}^p\in\myset{H}'$.

Similarly, for $\alpha,K>0$, the function
$q_{\alpha,K}(z)\coloneqq
((\abs{z}^p-\alpha)^+)\wedge K$
belongs to $\fspacedef$. Thus,
\[
\expt'[(\abs{Y}^p-\alpha)^+]
\leq\expt[(\abs{X}^p-\alpha)^+]
\longrightarrow0
\quad\text{as }\alpha\to\infty.
\]
Hence, $Y$ satisfies the required tail
integrability condition. Applying
\ref{thm:ext-fn-sp-eqdistn} gives
\[
\expt[\varphi(X)]
=\expt'[\varphi(Y)]
=\sup_{\lambda\in\Lambda}
\lexpt[\varphi(f(\lambda,\eta))].\qedhere
\]
\end{proof}

\begin{proof}[Proof of \ref{thm:ext-fn-sp-M-indep}]
Let $Z\coloneqq(X,Y)$ and define
\[
F((\lambda_1,\lambda_2),(u,v))
\coloneqq
\bigl(f(\lambda_1,u),g(\lambda_2,v)\bigr).
\]
By the definition of $\M$-independence,
$Z$ admits the $\M$-family representation
\[
Z\sim F(\Lambda_1\times\Lambda_2,
\mathbb{P}_{(\xi,\eta)}).
\]
Moreover, by \ref{lem:ext-joint-integrability},
$Z$ satisfies the $p$th-order tail
integrability condition.

Thus, applying \ref{thm:ext-fn-sp-M-family}
to $Z$ gives
\[
\expt[\varphi(X,Y)]
=
\sup_{(\lambda_1,\lambda_2)\in\Lambda_1\times\Lambda_2}
\lexpt\left[
\varphi\bigl(f(\lambda_1,\xi),g(\lambda_2,\eta)\bigr)
\right]
\]
for every $\varphi\in\fspace$ satisfying
\ref{eq:ext-fn-growth}.
\end{proof}

\subsection{Proofs in \ref{sec:amb-algebra}}

\begin{proof}[Proof of \ref{thm:amb-prod}]
By $G$-independence and the scaling identity \ref{eq:expt-scale},
\begin{equation}
\label{eq:amb-prod-form}
\begin{aligned}
\expt[XY]
&=\expt[\expt[xY]_{x=X}]\\
&=\expt[X^{+}\expt[Y]+X^{-}\expt[-Y]]\\
&=\expt[X^{+}\amb[Y]+X\mylower{\mu}_{Y}].
\end{aligned}
\end{equation}
Similarly, since $(-x)^{+}=x^{-}$,
\begin{equation}
\label{eq:amb-prod-form-2}
\expt[-XY]=\expt[X^{-}\amb[Y]+(-X)\mylower{\mu}_{Y}].
\end{equation}
Adding the two identities yields \ref{eq:thm-amb-prod-form}.

By subadditivity and the corresponding lower bound
$\expt[U+V]\geq\expt[U]-\expt[-V]$, we obtain
\[
\begin{alignedat}{2}
\amb[Y]\expt[X^{+}]-\expt[(-X)\mylower{\mu}_{Y}]
&\leq \;\expt[XY] &&\leq
\amb[Y]\expt[X^{+}]+\expt[X\mylower{\mu}_{Y}],\\
\amb[Y]\expt[X^{-}]-\expt[X\mylower{\mu}_{Y}]
&\leq \expt[-XY] &&\leq
\amb[Y]\expt[X^{-}]+\expt[(-X)\mylower{\mu}_{Y}].
\end{alignedat}
\]
By the absolute homogeneity of $\amb$ (\ref{prop:amb-scaling}),
\[
\expt[X\mylower{\mu}_{Y}]+\expt[(-X)\mylower{\mu}_{Y}]
=\amb[\mylower{\mu}_{Y}X]
=\abs{\mylower{\mu}_{Y}}\amb[X].
\]
Adding the respective lower and upper bounds yields
\ref{ineq:amb-prod-approx}.

Finally, subadditivity in the form
$\expt[U]+\expt[V]\geq\expt[U+V]$ gives
\begin{align*}
\amb[XY]
&=\expt[X^{+}\amb[Y]+X\mylower{\mu}_{Y}]
 +\expt[X^{-}\amb[Y]+(-X)\mylower{\mu}_{Y}]\\
&\geq\expt[(X^{+}+X^{-})\amb[Y]]
=\expt[|X|]\amb[Y],
\end{align*}
which proves \ref{ineq:amb-prod-lower}.
\end{proof}

\begin{proof}[Proof of \ref{thm:amb-prod-0}]
If $\amb[Y]=0$, write $\expt[Y]=-\expt[-Y]=\mu_Y$.
Then \ref{eq:amb-prod-form,eq:amb-prod-form-2} and
\ref{prop:amb-scaling} give
\[
\amb[XY]=\expt[\mu_Y X]+\expt[-\mu_Y X]
=\amb[\mu_Y X]=\abs{\mu_Y}\amb[X],
\]
which proves \ref{eq:amb-prod-Y-zero}.

If $\amb[X]=0$, \ref{ineq:amb-prod-approx} and \ref{lem:amb-pos-neg}
give
\[
\amb[XY]=\amb[Y](\expt[X^{+}]+\expt[X^{-}])
=\expt[\abs{X}]\amb[Y].
\]
Since $\expt[\abs{X}]\geq0$, \ref{prop:amb-scaling} yields
$
\amb[\expt[\abs{X}]Y]
$,
proving \ref{eq:amb-prod-X-zero}.
\end{proof}

\FloatBarrier

\section{Additional empirical results for ambiguity spectra}
\label{sec:ap-amb-spec}
This appendix presents additional empirical results for the ambiguity
spectra with window sizes $n=51$ and $n=151$, complementing the analysis
with $n=101$ in \ref{subsec:amb-spec-log-return}. The same methodology
and simulation procedure are used to examine whether the qualitative
patterns observed in the main text persist across window sizes.

\paragraph*{Comparison across window sizes}

\begin{figure}[tbp]
    \centering
    \includegraphics[width=0.9\linewidth]{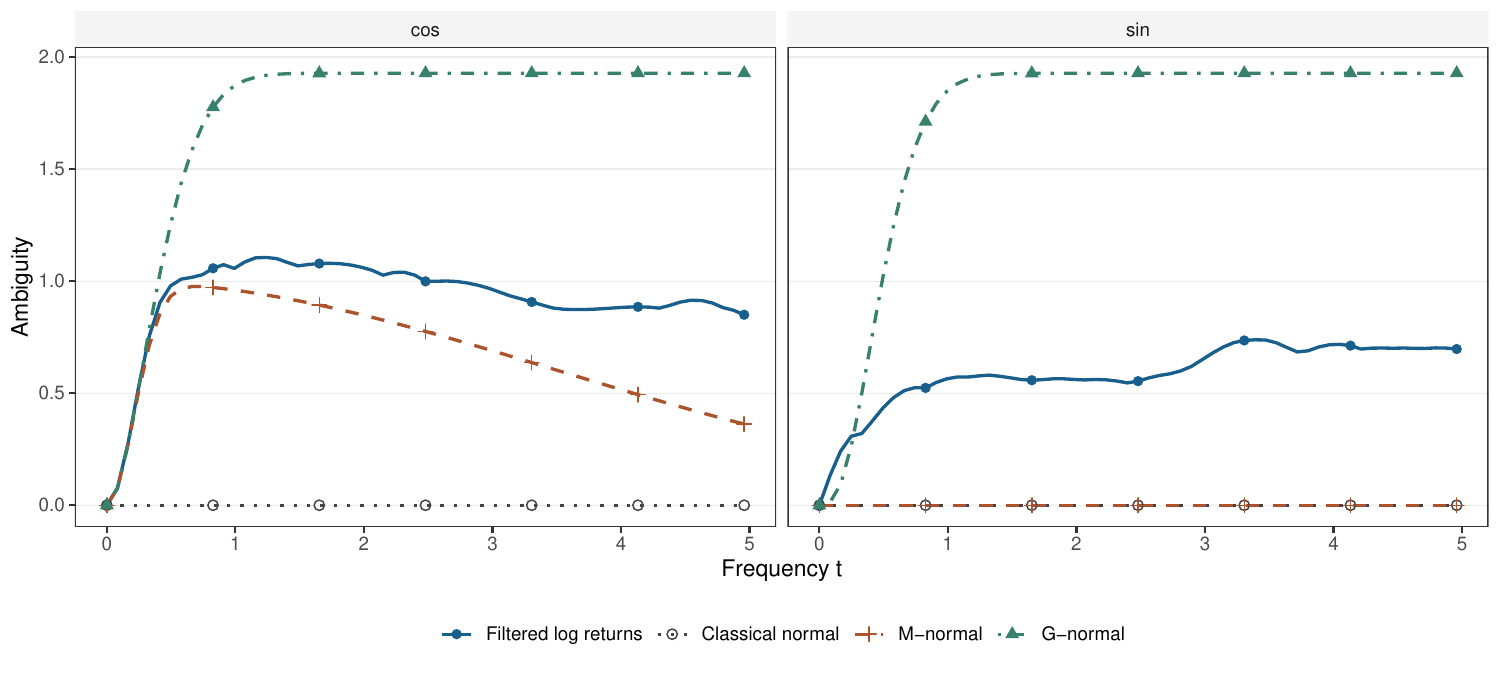}
    \caption{Empirical ambiguity spectrum and population normal
    benchmarks for window size $n=51$.
    Cosine and sine spectra are shown on the left and right,
    respectively.}
    \label{fig:amb-spec-log-return-w50}
\end{figure}

\begin{figure}[tbp]
    \centering
    \includegraphics[width=0.9\linewidth]{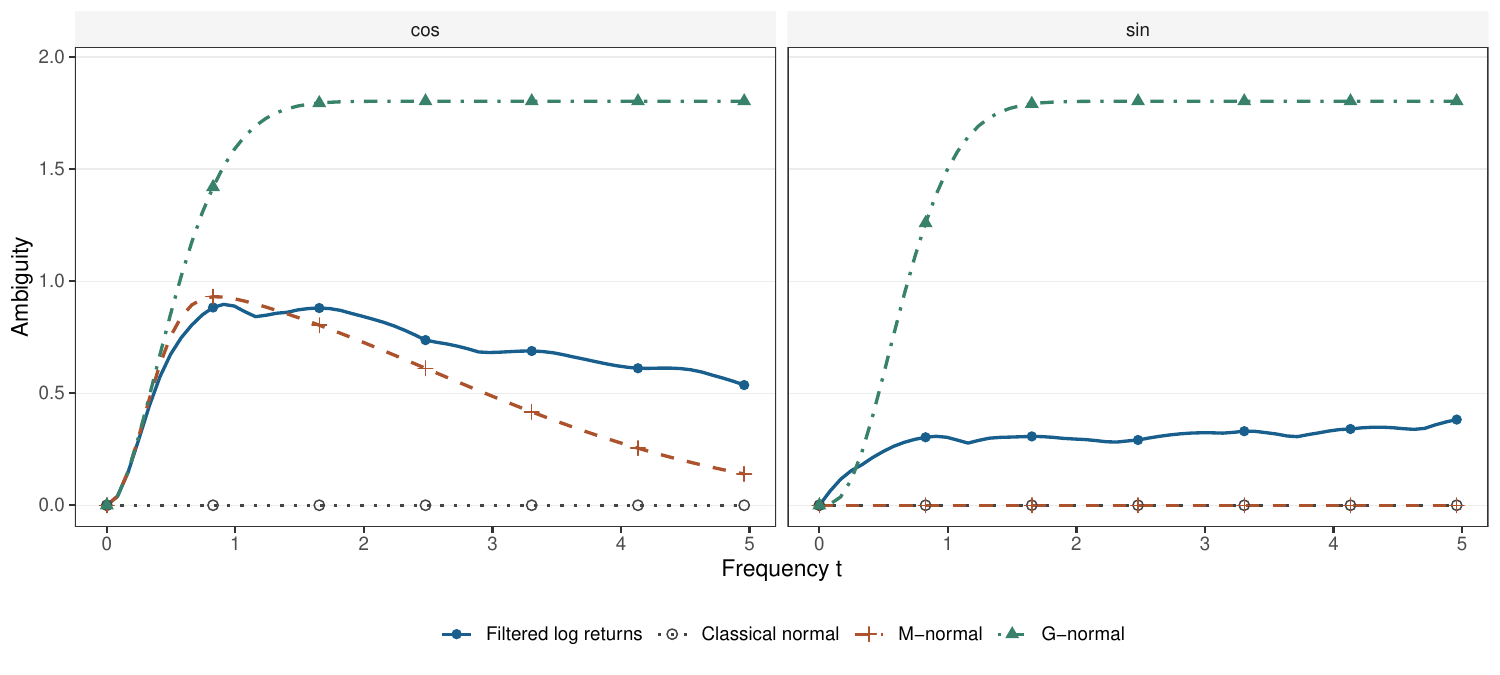}
    \caption{Empirical ambiguity spectrum and population normal
    benchmarks for window size $n=151$.
    Cosine and sine spectra are shown on the left and right,
    respectively.}
    \label{fig:amb-spec-log-return-w150}
\end{figure}

\ref{fig:amb-spec-log-return-w50,fig:amb-spec-log-return-w150}
present the empirical spectra
and the corresponding population normal benchmarks for
$n=51$ and $n=151$, respectively.
The procedure is the same as in \ref{subsec:amb-spec-log-return}, with the rolling-window
size changed and the step size fixed at one.
The variance intervals used for the $\M$-normal and numerical
$G$-normal benchmarks are approximately
$[0.083,23.259]$ and $[0.160,12.059]$, respectively,
in squared percentage-point units.
Thus, the benchmark parameters are recalibrated for each window size,
while the full-sample scale and frequency grid remain unchanged.

The principal qualitative patterns observed for $n=101$
remain broadly consistent across the additional window sizes.

\paragraph*{Sampling variability across window sizes}

\begin{figure}[tbp]
    \centering
    \includegraphics[width=0.9\linewidth]{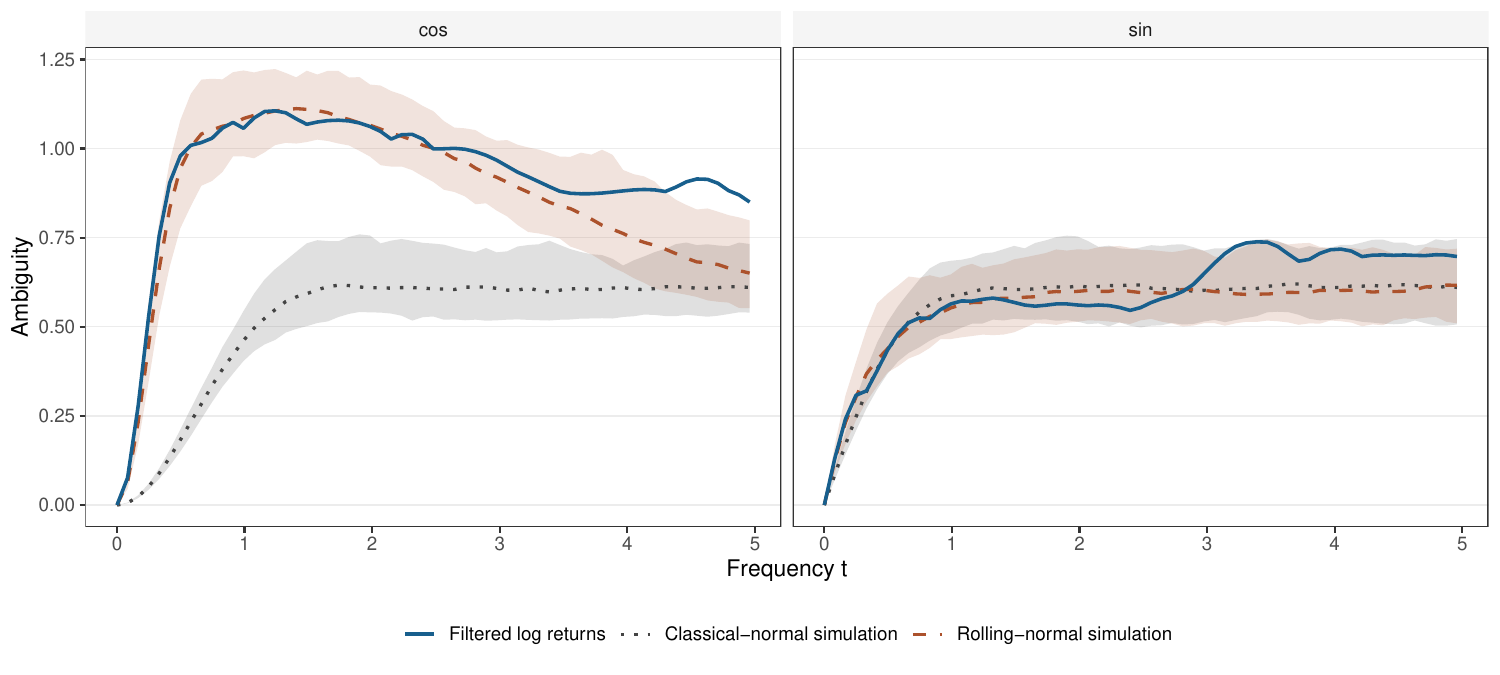}
    \caption{Sampling-variability comparison for window size $n=51$.
    The observed cosine (left) and sine (right) spectra are compared
    with classical-normal and rolling-variance normal simulations.
    Lines show simulation medians and shading indicates pointwise
    95\% Monte Carlo envelopes.}
    \label{fig:amb-spec-log-return-sample-w50}
\end{figure}

\begin{figure}[tbp]
    \centering
    \includegraphics[width=0.9\linewidth]{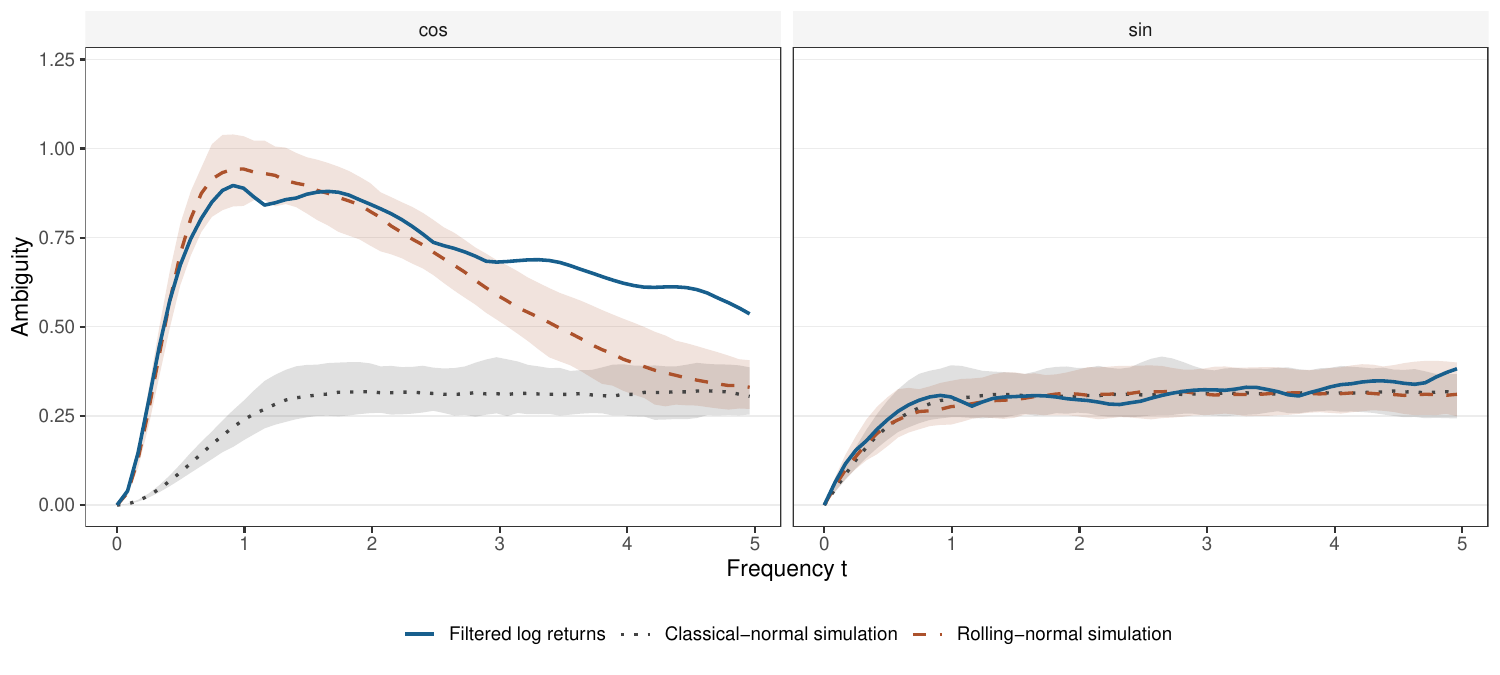}
    \caption{Sampling-variability comparison for window size $n=151$.
    The observed cosine (left) and sine (right) spectra are compared
    with classical-normal and rolling-variance normal simulations.
    Lines show simulation medians and shading indicates pointwise
    95\% Monte Carlo envelopes.}
    \label{fig:amb-spec-log-return-sample-w150}
\end{figure}

\ref{fig:amb-spec-log-return-sample-w50,fig:amb-spec-log-return-sample-w150}
report the corresponding
sampling-variability comparisons.
As in the main text, the observed spectra are compared with
classical-normal and rolling-variance normal simulation benchmarks,
using $B=100$ simulated paths.
The simulation curves represent pointwise medians, and the shaded
regions represent pointwise 95\% Monte Carlo envelopes.
The rolling-variance simulations use the fitted local variance
profiles corresponding to each window size.

The overall patterns remain consistent with the $n=101$ results
in \ref{subsec:amb-spec-log-return}.
The empirical cosine spectrum continues to exhibit substantial
separation from the classical-normal benchmark and separation
from the rolling-normal benchmark toward higher frequencies.
As the window size increases, the empirical ambiguity magnitudes
generally decrease, and the sine spectrum becomes smoother,
while retaining a modest upward tendency at higher frequencies.
Although local envelope exceedances vary with window size,
the main qualitative patterns persist across the three window sizes.
As in the main text, these pointwise envelopes are conditional on
the fitted variance profiles and neither account for
variance-estimation uncertainty nor provide simultaneous coverage
over frequencies.

\FloatBarrier

\bibliographystyle{apalike}
\bibliography{references}
\end{document}